\documentclass[11pt,reqno]{amsart}
\usepackage[T1]{fontenc}
\usepackage{lmodern,amssymb,mathtools,amscd,booktabs}
\usepackage[expansion=false]{microtype}
\usepackage[letterpaper,textwidth=6.15in,textheight=8.65in,centering,headsep=17pt]{geometry}
\usepackage{xcolor,tikz}
\newcommand{\statementroom}[1]{\par
  \ifdim\dimexpr\pagegoal-\pagetotal\relax<#1\baselineskip\relax
    \newpage
  \fi}
\newcommand{\proofpart}[1]{\par\smallskip\noindent\emph{#1.}\enspace}
\definecolor{ink}{RGB}{23,67,96}
\definecolor{sea}{RGB}{1,90,94}
\usepackage[colorlinks,linkcolor=ink,citecolor=sea,urlcolor=sea,bookmarksnumbered]{hyperref}
\hypersetup{pdftitle={Signature classes before assembly on non-Witt spaces with isolated conical points},pdfauthor={Mingyu Liu},pdfsubject={Extension and realization in complex K-homology}}
\usepackage[capitalize,noabbrev]{cleveref}
\allowdisplaybreaks[1]
\numberwithin{equation}{section}
\newtheorem{main}{Theorem}

\crefname{main}{Theorem}{Theorems}
\newtheorem{theorem}{Theorem}[section]
\newtheorem{lemma}[theorem]{Lemma}
\newtheorem{prop}[theorem]{Proposition}
\newtheorem{cor}[theorem]{Corollary}
\theoremstyle{definition}
\newtheorem{definition}[theorem]{Definition}

\theoremstyle{remark}
\newtheorem{remark}[theorem]{Remark}
\newcommand{\Q}{\mathbb Q}
\newcommand{\Z}{\mathbb Z}
\newcommand{\C}{\mathbb C}
\newcommand{\R}{\mathbb R}
\newcommand{\HH}{\mathcal H}
\newcommand{\La}{\Lambda}
\newcommand{\Ga}{\Gamma}
\newcommand{\A}{C_r^*(\Gamma)}
\newcommand{\CL}{C_L^*}
\newcommand{\LK}{\mathcal L}
\newcommand{\eps}{\varepsilon}
\newcommand{\ip}{\mathrm i}
\newcommand{\ev}{\mathrm{ev}}
\newcommand{\sm}{\smallsetminus}
\newcommand{\id}{\mathrm{id}}
\newcommand{\DP}{\mathbb D}
\newcommand{\dd}{\partial}
\newcommand{\aw}{\Delta^+}
\newcommand{\tensorG}{\mathbin{\otimes_{\!\Ga}^{\mathrm{diag}}}}
\newcommand{\An}{\mathcal D}
\newcommand{\Kc}{\kappa}
\newcommand{\Ka}{\alpha}

\DeclareMathOperator{\Cone}{Cone}
\DeclareMathOperator{\Hom}{Hom}
\DeclareMathOperator{\im}{im}
\DeclareMathOperator{\Ann}{Ann}
\DeclareMathOperator{\Sign}{Sign}

\DeclareMathOperator{\Int}{int}
\DeclareMathOperator{\wind}{wind}

\DeclareMathOperator{\sd}{sd}
\DeclareMathOperator{\diag}{diag}

\newcommand{\cay}{\mathsf c}
\title[Signature classes before assembly]{Signature classes before assembly on non-Witt spaces\\ with isolated conical points}
\author{Mingyu Liu}
\address{Suzhou Vocational Health College, Suzhou, China}
\email{liumingyu@szhct.edu.cn}
\date{29 December 2026}
\begin{document}
\begin{abstract}
Let $X$ be obtained by coning off the boundary components of a compact
oriented PL manifold $M$ of odd dimension at least three, one cone
per component. We ask when the signature class on the interior,
defined by restriction from the double, extends to $K_1(X)$.
We prove that the extension exists if and only if each link has
signature zero, and that it is then unique.

We realize this class by truncating rational simplicial chains at
middle Lagrangians on the links. Different choices can change the
homology of the complex. Uniform contractions on ordered subdivisions
give the same signature class for all choices, and a single
triangulation suffices to compute its higher indices and prove a
cutting formula. For a compatible smoothing and a suitably scaled conic
metric of product type near the cut, a direct odd-dimensional comparison
on the double identifies the class integrally with the analytic signature
on even forms for every self-dual Cheeger boundary condition.

In dimension five we exhibit a signature class of infinite order
whose image under the classifying map has order two and whose
higher indices all vanish. Comparison with a double cover yields an
element of order two on the space itself with the same nonzero image.
\end{abstract}
\maketitle

\section{Introduction}\label{sec:intro}

Cap both ends of $T^2\times[0,1]$ by cones. At each tip choose a
rational line in $H_1(T^2;\Q)$ whose cycles we allow to bound in the
cone. If we fill the meridian at both ends, the longitude survives in
degree one and the two meridian caps together form a two-cycle.
Filling the longitude at the second end makes both classes disappear.
What happens to the odd signature class?

Write $X=\Sigma T^2$ and denote the meridian and longitude by $x,y$.
We use $K_1$ for complex analytic $K$-homology and $K^1$ for complex
$K$-theory. A small ball in the open cylinder gives a test class
$\beta\in K^1(X)$ by extending its compactly supported Bott generator
by zero. With the even-form normalization of \eqref{eq:signature}
and \eqref{eq:analytic}, both choices give the same
$\Kc(X)\in K_1(X)\cong\Z$.
\begin{center}
\begin{tabular}{@{}lcc@{}}
\toprule
Lines filled at the two ends & $(\Q x,\Q x)$ & $(\Q x,\Q y)$\\
\midrule
Betti numbers $(b_1,b_2)$ of the truncated complex & $(1,1)$ & $(0,0)$\\
Local pairing $|\langle\beta,\Kc(X)\rangle|$ & $2$ & $2$\\
Higher index for any $f:X\to B\Ga$ & $0$ & $0$\\
\bottomrule
\end{tabular}
\end{center}
Since $X$ is simply connected, every map $f:X\to B\Ga$ is
null-homotopic. Thus $f_*$ already kills the class before assembly.
The middle row records what survives on $X$ itself. We compute the
pairing on the double $T^3$ in \S\S\ref{sec:suspension}--\ref{sec:torus},
where two Clifford summands of the same sign account for the factor of two.

The two fillings agree on the open cylinder. How much freedom can
there be in extending a signature class across its two ends?

\subsection{The extension problem}
A second suspension shows that even existence is at issue. Replace
$T^2$ by $\mathbb{CP}^2$. The two boundary signatures are $-1$ and $1$.
Their sum vanishes, yet the signature class on the cylinder does
not extend across the two tips of $\Sigma\mathbb{CP}^2$. Identifying
the tips allows the obstructions to cancel (\cref{cor:blocks}).
For the two suspensions in the theory of self-dual data see
\cite[Example 2]{ABLMP}.

Let $M^n$ be a compact oriented PL manifold, $n=2s+1$, $s\ge1$,
and orient the components $F_a$ of $\dd M$ by the outward normal first
convention. In even ambient dimension the links would be odd dimensional,
so isolated conical points would automatically be Witt. Put
\begin{equation}\label{eq:space}
 X=M\cup_{\dd M}\coprod_a v_a*F_a,\qquad
 O=\Int M,\qquad Y=M/\dd M .
\end{equation}
Thus $X$ has one vertex per boundary component, whereas $Y$ has one
point $o$ for the entire boundary. The open core $O$ excludes the
cones, including their bases. We allow closed components of $M$,
and take $Y=M_+$ with a disjoint basepoint if $\dd M$ is empty.

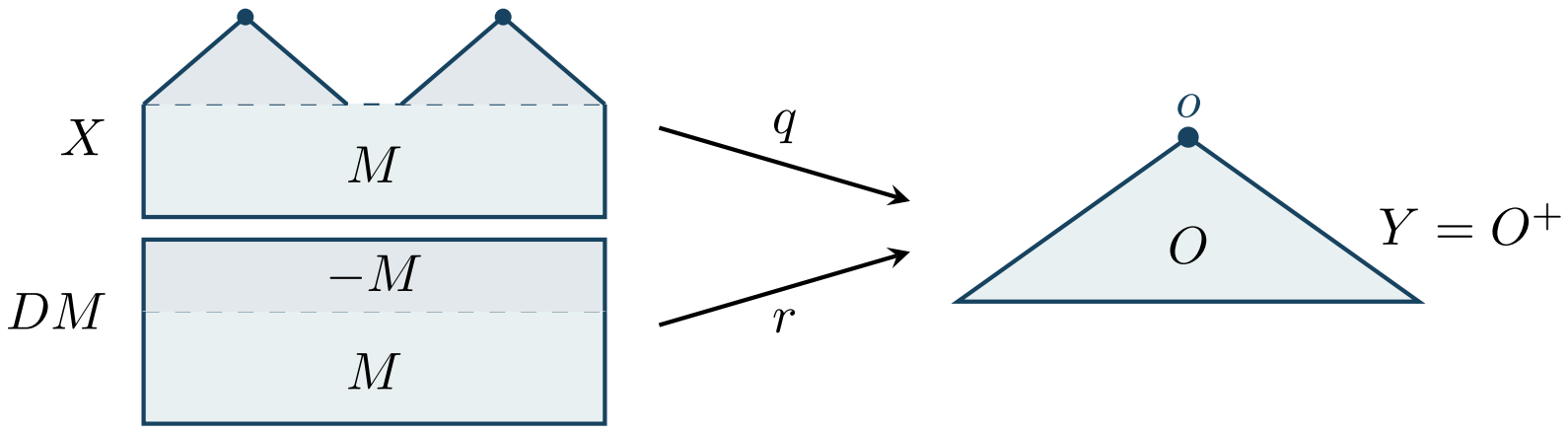
\begin{figure}[ht]
\centering
\begin{tikzpicture}[x=0.91cm,y=0.63cm,>=stealth,font=\small]
\foreach \h in {0,2.2}{
\fill[sea!9] (0,\h) rectangle (3.4,\h+1.2);
\draw[ink,thick] (0,\h+1.2)--(0,\h)--(3.4,\h)--(3.4,\h+1.2);
\draw[ink,dashed] (0,\h+1.2)--(3.4,\h+1.2);
\node at (1.7,\h+.56) {$M$};
}
\fill[ink!12] (0,3.4)--(.75,4.33)--(1.5,3.4)--cycle
(1.9,3.4)--(2.65,4.33)--(3.4,3.4)--cycle;
\draw[ink,thick] (0,3.4)--(.75,4.33)--(1.5,3.4)
(1.9,3.4)--(2.65,4.33)--(3.4,3.4);
\foreach \x in {.75,2.65}{\fill[ink] (\x,4.33) circle (1.6pt);}
\node[left] at (-.12,3.05) {$X$};
\node[left] at (-.12,1.2) {$DM$};
\fill[ink!12] (0,1.2) rectangle (3.4,1.96);
\draw[ink,thick] (0,1.2)--(0,1.96)--(3.4,1.96)--(3.4,1.2);
\node at (1.7,1.58) {$-M$};
\draw[->,thick] (3.8,3.15)--(5.65,2.37) node[midway,above] {$q$};
\draw[->,thick] (3.8,1.05)--(5.65,1.83) node[midway,below] {$r$};
\filldraw[fill=sea!9,draw=ink,thick] (6,1.3)--(9.4,1.3)--(7.7,3.05)--cycle;
\node at (7.7,1.9) {$O$};
\fill[ink] (7.7,3.05) circle (2pt) node[above] {$o$};
\node[right] at (8.95,2.13) {$Y=O^+$};
\end{tikzpicture}
\caption{Both maps fix $O$. The caps of $X$ and the second half of
$DM$ collapse to $o$, including the dashed cut. Only identifying the
tips leaves the rest of the caps intact.}\label{fig:collapse}
\end{figure}

Both $X$ and the double $DM=M\cup_{\dd M}(-M)$ contain $O$.
Collapsing its exterior gives the maps $q:X\to Y$ and $r:DM\to Y$
of \cref{fig:collapse}.
Since $Y=O^+$, split exactness at $o$ identifies $K_1(Y)$ with
$KK_1(C_0(O),\C)$. We specify the class on $O$ by
\[
                    \eta_M=r_*\Kc(DM)\in K_1(Y).
\]
Here $\Kc(DM)$ uses the closed PL construction with the convention
of \cref{def:index}. Any oriented closed PL filling of the same core
gives this restriction (\cref{lem:ext}).

Let $Z=X\setminus O$. Each component of $Z$ is a closed cone, so
$K_1(Z)=0$ and $K_0(Z)$ has one generator per tip. The exact sequence
of the pair takes the form
\begin{equation}\label{eq:obstructionseq}
 0\longrightarrow K_1(X)\xrightarrow{q_*}K_1(Y)
 \xrightarrow{\delta} \bigoplus_a\Z .
\end{equation}
Injectivity of $q_*$ settles uniqueness. To decide existence we
must evaluate $\delta$ on $\eta_M$.

\begin{main}[Extension criterion]\label{main:A}
For a sign $\varepsilon\in\{1,-1\}$ fixed by our conventions and common to all ends,
\[
 \delta(\eta_M)_a=\varepsilon\,\operatorname{sign}(F_a)
 \qquad\text{for every }a,
\]
with signature zero in dimension $4k+2$. Thus $\eta_M$ lifts uniquely
to $K_1(X)$ if and only if all link signatures vanish, equivalently
if each middle intersection space $H_s(F_a;\Q)$ admits a Lagrangian.
\end{main}

We compute each coordinate in \cref{sec:criterion} by moving a collar
of $F_a$ to $S^1\times F_a$. The comparison uses only closed manifolds
and applies even when no link markings exist.

\subsection{Realizing the extension}
Suppose now that we can choose a \emph{marking} $\LK=(L_a)_a$, where
\[
 H_a=H_s(F_a;\Q),\qquad L_a=L_a^{\perp_{I_a}}\subset H_a
\]
for the middle intersection form $I_a$. To fill the classes in $L_a$
without choosing representatives, we cone every cycle representing
one of them, including every boundary. For an $(s+1)$-chain $y$
on the link, coning its boundary $by$ creates the cycle $y-v_a*by$.
The chain $v_a*y$ fills it one degree higher.
This explains why two consecutive degrees enter the truncation
(\cref{prop:defect}). The resulting complex is
\[
 K(X,\LK)=\Cone\left(\bigoplus_a E(F_a,L_a)\longrightarrow C_*(M;\Q)\right),
\]
where $E$ consists of all link chains above degree $s$, the cycles
representing $L_a$ in degree $s$, and zero below.

\begin{main}[Controlled PL realization]\label{main:B}
On ordered midpoint subdivisions, the mapping cones of chain duality
and adjacent subdivision for $K(X,\LK)$ admit contractions of uniformly
bounded norm and propagation $O(2^{-j})$ at level $j$ in the ambient
metric of $X$. The stabilized odd signature representatives define
a class $\Kc(X)\in K_1(\CL(X))\cong K_1(X)$ satisfying
\begin{equation}\label{eq:collmain}
                   q_*\Kc(X)=r_*\Kc(DM).
\end{equation}
It is independent of the initial compatible PL triangulation and
of the markings.
\end{main}

Why does agreement of the chains on the core suffice? The inverse
in \eqref{eq:signature} can couple distant simplices. The uniform
bounds let us approximate it to any fixed accuracy by a polynomial
of bounded degree. After collapse the two polynomial models can
differ only in a shrinking neighborhood of $o$.

For a countable discrete group $\Ga$ and $f:X\to B\Ga$ classifying
a principal cover, \cref{prop:asm} computes the Mishchenko pairing
on any one compatible triangulation by the finite higher signature
\[
 \mu_f(\Kc(X))=\Sign_\Ga(X,\LK,f)\quad\text{in }K_1(\A).
\]
To separate the two ways this pairing can lose information, write it as the composite
\[
 K_1(X)\xrightarrow{\ f_*\ }K_1(B\Ga)
       \xrightarrow{\ \mu_\Ga\ }K_1(\A).
\]
Here $K_1(B\Ga)$ is the direct limit over finite subcomplexes and
$\mu_\Ga$ is the Mishchenko map. On $\Sigma T^2$ the first arrow
kills the class. Can a class survive the first arrow and vanish under the second?

\subsection{A finite cutting formula}
We omit $\LK$ for closed manifolds.

\begin{main}[Finite duality and cutting]\label{main:C}
The lifted complex admits symmetric chain duality over $\Q\Ga$.
Its signature over $\A$ is independent of the markings and invariant
under compatible PL subdivision, oriented homotopy equivalences of
marked pairs over $B\Ga$ and the resolved bordisms of \cref{cor:bord}.

Cut a closed oriented PL $n$-manifold $P$ along $F$ into
$M_1$ and $M_2$, each with full boundary $F$. Suppose every
component of $F$ admits a rational middle Lagrangian and that
$g:P\to B\Ga$ is null-homotopic on each component of $F$. Use the same
null-homotopies and Lagrangians to cap the two sides, obtaining
$(X_j,g_j)$. Then
\[
 \Sign_\Ga(P,g)=\Sign_\Ga(X_1,\LK,g_1)+\Sign_\Ga(X_2,\LK,g_2).
\]
\end{main}

For the double, deform $f$ to take one common value on all closed
cones. Let $f_D$ agree with the deformed map on the first half of
$DM$ and be constant on the other. Since the second capped half has
zero index, cutting gives
\begin{equation}\label{eq:doublemain}
       \Sign_\Ga(X,\LK,f)=\Sign_\Ga(DM,f_D).
\end{equation}
The right side is independent of the homotopy used to define $f_D$.
We will also recover cutting by pairing classes after collapse.
The finite proof constructs the algebraic null-bordism itself, for
arbitrary cuts with the prescribed cap extensions.

\subsection{Comparison with the odd analytic class}
On a smooth conic space the de Rham operator requires a choice of
domain at each tip. Why should its signature class agree with the
one obtained by filling rational cycles, especially if the two
choices are unrelated? On the common open core the boundary conditions
are invisible. This observation reduces the comparison to the closed
double and leads to a result of independent interest.

\begin{main}[Direct odd comparison on closed manifolds]\label{main:D}
Let $N$ be a closed oriented smooth manifold of dimension $2s+1$
with a compatible smooth triangulation. Under the localization
isomorphism $\ell_-$ of \cref{lem:compression}, the simplicial
signature class and the analytic signature class on even forms satisfy
\[
                  \Kc(N)=\Ka(N)\quad\text{in } K_1(N).
\]
\end{main}

In the signature product formula a circle contributes a factor of
two when the other factor is odd and a factor of one when it is even
\cite[Lemma 6]{RW}. Thus a comparison on $N\times S^1$ alone could
leave an ambiguity of order two on $N$. We work in odd degree throughout.
The main difficulty is to pass from a comparison at each subdivision level
to a uniform inverse bound on the Hilbert direct sum. We explain
this step in \cref{sec:uniformDR}.

\begin{main}[Analytic identification]\label{main:E}
Assume that the link signatures vanish and fix any rational marking.
Suppose $(M,\dd M)$ has a compatible smoothing with a smooth
triangulation inducing the given PL structure. Equip $X$ with a
suitably scaled metric, exactly conic near the tips and of product
type in a collar of $\dd M$. For any self-dual Cheeger data $\mathcal W$, write
$\Ka(X)$ for the class of $\ip B_{\mathcal W}S_g$ on even forms,
where $B_{\mathcal W}$ is the Cheeger de Rham operator and $S_g$ the
phased Hodge star. Then
\begin{equation}\label{eq:anmain}
 \Kc(X)=\Ka(X)\quad\text{in }K_1(X),\qquad
 \Sign_\Ga(X,\LK,f)=\mu_f(\Ka(X)).
\end{equation}
\end{main}

Indeed, analytic locality gives $q_*\Ka(X)=r_*\Ka(DM)$. Together
with \eqref{eq:collmain} this gives
\[
 q_*(\Kc(X)-\Ka(X))=r_*(\Kc(DM)-\Ka(DM)).
\]
By \cref{main:D} the right side vanishes. Injectivity of $q_*$
then gives equality for independently chosen $\LK$ and $\mathcal W$.

The order-two ambiguity has a geometric counterpart. On
$\mathbb{RP}^5\mathbin{\#}\Sigma(S^2\times S^2)$ the double cover
provides a second class with the same image after inverting $2$.
The classifying map distinguishes them, but assembly kills both
(\cref{prop:rp}). By comparison, replacing $\mathbb{RP}^5$ by
$S^1\times\mathbb{CP}^2$ gives a primitive higher index.

The class and its higher indices also have different invariance
properties. An orientation-preserving PL isomorphism transports the
class itself. For an oriented homotopy equivalence of pairs we compare
the higher indices. We can transport markings across the boundary
maps and then use independence to remove that choice.

\statementroom{11}
\begin{cor}[Consequences for the analytic signature]\label[corollary]{cor:analytic}
Under the hypotheses of \cref{main:E}, the analytic class is
independent of the compatible smoothing, the admissible metric and
the self-dual data. An orientation-preserving PL isomorphism of pairs
$h$ induces $\hat h_*\Ka(X)=\Ka(X')$ under conical extension.

If instead $h:(M,\dd M)\to(M',\dd M')$ is an orientation-preserving
homotopy equivalence of pairs matching boundary components by homotopy
equivalences, and $f\simeq f'\hat h$, then
\[
       \mu_f(\Ka(X))=\mu_{f'}(\Ka(X'))\quad\text{in }K_1(\A).
\]
No matching condition on the self-dual data is required.
\end{cor}
For a fixed smoothing, locality and injectivity already give
independence of the metric and self-dual data. Even the assertion
about higher indices can be obtained by doubling the homotopy
equivalence with compatible classifying maps (\cref{rem:indexproof}).
The PL realization goes further. It defines the class without a
smoothing and computes its pairings on a single triangulation.
Through \cref{main:E} it also compares analytic classes across
different compatible smoothings. We prove \cref{cor:analytic} at
the end of \cref{sec:analytic}.

\subsection{Relation to earlier work}
Cheeger introduced the analytic study of conic singularities
\cite{Cheeger80,Cheeger}. The signature package on Witt spaces
\cite{Witt} and the theory of ideal boundary conditions on Cheeger
spaces \cite{ALMP,Hodge} provide the analytic setting here. For
the relation between self-dual sheaves, mezzoperversities and $L^2$
cohomology see \cite[Theorems 4.1 and 5.7]{ABLMP}.

Banagl proved independence of the numerical signature and rational
homology $L$-classes in the self-dual sheaf setting
\cite[Theorems 4.1 and 5.2]{Banagl}. See also \cite{BanaglBook} for
Verdier duality and \cite[Theorem 6.6]{ALMP} for the Chern character.
For Cheeger spaces Albin and Piazza prove independence of the index
from the self-dual mezzoperversity in $K_*(\A)\otimes\Z[1/2]$
\cite[Theorem 4.1(5) and Remark 9]{AP}. We restrict the singular set
to isolated points. In return, the injection in
\eqref{eq:obstructionseq} lets us compare the classes on $X$ itself,
including their $2$-primary information. For the broader problem of
extending elliptic data across a stratum see \cite[\S8]{NSS}.

The closest antecedents on the chain side are Chapter~3 of the
author's dissertation \cite{LiuTh} and \S\S3--5 of \cite{Liu}.
The latter proposes controlled duality and higher signatures
and defines a localization class
\cite[Theorems 3.12 and 4.1, Definition 4.4]{Liu}, and discusses
the link signature condition \cite[Remark 5.2]{Liu}. We fix the
point stratification throughout, excluding the additional Witt strata
of \cite[Definition 3.1]{Liu}. Even here the choice of chain
representatives matters. With all representatives allowed and the
kernel interpretation of \cite[(3.5)--(3.6)]{Liu} specified in
\cref{sec:trunc}, the proposed inclusion fails to induce an
isomorphism in degree $s+1$. \Cref{prop:defect} computes the defect,
one copy of the boundary space $B_s$ for each link. We construct
duality directly on the two-degree modification and identify the
resulting class by its restriction to the open core. This avoids
both the appeal to \cite[Lemma 3.3]{Liu} under this
interpretation and the controlled comparison on the singular
space stated in \cite[Theorem 5.3]{Liu}.

On Witt spaces Higson and Xie \cite{HX} use the equivalence of the
two middle perversities. Here the middle homology of a link can
survive. To extend duality we fill the projected diagonal in the
tensor square of the truncated cone. Our truncation is on rational chains.
For spatial truncation see \cite{BH}. Related constructions
include the $L$-homology fundamental class of an IP-space \cite{BLM}
and groupoid $K$-duality for singular spaces \cite{DL,DL09}.

For closed manifolds, Weinberger, Xie and Yu \cite[Appendix B.1]{WXY}
construct a PL localization class by subdivision. The comparison
in \cref{main:D} builds on the de Rham method of Higson and Roe
\cite[\S\S5.2--5.3]{HR2}. Hongzhi Liu, Xie and Yu
\cite[p.~3 and Lemmas 4.1 and 4.3]{LXY} give the even-dimensional
comparison in equivariant localization theory and describe the odd
case as parallel. We carry out the odd argument with the even-form
normalization, proving exactness for the actual images on the Hilbert
direct sum. This is where uniform control of the primitives enters.

When both versions are listed, references to numbered results follow
the indicated preprint, including the English version of \cite{LXY}.

\subsection{Guide to the proofs}
We first prove \cref{main:C} because all the cancellations for
cutting already occur on a single triangulation. For \cref{main:B}
we must follow the same complexes through successive subdivisions.
The proof of \cref{main:A} then uses just the closed-manifold part
of this construction to read the obstruction on a collar.
\begin{center}
\small
\begin{tabular}{@{}lll@{}}
\toprule
Starting point & Main step & Conclusion\\
\midrule
Duality and subdivision (\S\S2--4) & Fold kernel (\S5) & \cref{main:C}\\
Uniform contractions (\S6) & Localization and collapse (\S\S7--8) & \cref{main:B}\\
Closed cases of \cref{prop:asm,lem:ext} & Winding on a collar (\S8.4) & \cref{main:A}\\
\cref{lem:late} & Uniform de Rham comparison (\S9.4) & \cref{main:D}\\
\cref{main:B,main:D} & Analytic locality (\S9.2) & \cref{main:E}\\
\bottomrule
\end{tabular}
\end{center}
Two comparisons in this table use the same idea. A common refinement
compares two subdivision towers one level at a time, and smoothing
compares chains with forms at each scale. Neither construction
supplies homotopies compatible across levels. By first fixing a
Spanier--Whitehead $K$-duality class, we can test equality on
sufficiently late slices in both settings (\cref{lem:compression,lem:late}).
Section~\ref{sec:examples} follows the signature class through
both arrows of the higher index map in three examples.

\section{Truncation at a conical point}\label{sec:trunc}

We keep $O=\Int M$ fixed when restricting classes. To build chains,
however, we remove a small star at each tip. Subdivision changes
its boundary, so we first describe how to carry a marking from
one such link to the next.

Give $X$ the PL structure obtained by adjoining the conical joins
to $M$, marking just the vertices $v_a$, even when $H_a=0$. A finite
triangulation is compatible if it contains these vertices and their
closed stars are disjoint and contained in the respective cones.
Coning the boundary of a triangulated pair gives such a triangulation.
For any other PL triangulation containing the marked vertices, the
star conditions hold after sufficiently many subdivisions. We take
each subdivision to be linear in the old simplices.

Removing the open vertex stars of $\mathcal T$ leaves a compact
manifold $M_{\mathcal T}$ bounded by the actual vertex links
$F_{a,\mathcal T}$. It may include collars outside $M$. To transport
the markings, let $U$ be an original cone and $V$ the corresponding
closed star. Choose a smaller radial copy $U'$ of $U$ in $\Int V$
and then, in star coordinates, a copy $V'$ of $V$ in $\Int U'$.
After puncturing, consider the inclusions
\[
                        V'\subset U'\subset V\subset U .
\]
Both two-step composites are homotopy equivalences by radial contraction. It follows that all three inclusions induce homology
isomorphisms. Retraction onto the links identifies their homology,
and the cobordism between $\dd U'$ and $\dd V$ identifies the
oriented fundamental classes.

\subsection{Which cycles may bound?}
Coning an $s$-cycle makes it a boundary. To prescribe exactly which
classes disappear in degree $s$, we take the inverse image of $L$
in the cycle space. This choice also dictates which chains we need
in degree $s+1$ on the link.

Use finite simplicial chains over $\Q$ with differential $b$.
On a single link put $C=C_*(F)$, $Z_i=\ker b_i$, $B_i=\im b_{i+1}$,
$H=H_s(F)$, and let $\pi:Z_s\to H$ be the quotient. For any subspace
$L\subset H$ put $Z_L=\pi^{-1}L$. The Lagrangian hypothesis first enters
in \cref{lem:obstruction}.

\statementroom{6}
\begin{definition}\label[definition]{def:trunc}
The upper part of the link complex with prescribed middle homology is
\[
 E_i=E_i(F,L)=
 \begin{cases}
 0&i<s,\\ Z_L&i=s,\\ C_i&i>s.
 \end{cases}
\]
Set $D=D(F,L)=\Cone(E\hookrightarrow C)$ and $R=D/C$. Our convention is
\begin{equation}\label{eq:diff}
 D_i=C_i\oplus E_{i-1},\qquad b(x,y)=(bx+y,-by).
\end{equation}
The second summand denotes $v*y$, with the cone vertex placed first.
Write $C_M=C_*(M_{\mathcal T})$ and
$D_a=D(F_{a,\mathcal T},L_a)$, using the transported markings. Set
\begin{equation}\label{eq:global}
 K(X,\LK)= C_M\cup_{\oplus C_*(F_{a,\mathcal T})}\bigoplus_a D_a
       =\Cone\left(\bigoplus_a E_a\longrightarrow C_M\right).
\end{equation}
\end{definition}

In a calculation on one triangulation we suppress $\mathcal T$ on the
core and links. Since $B_s\subset Z_L\subset Z_s$, the truncation is a
subcomplex. The pushout in \eqref{eq:global} identifies both copies of each
link. In the initial coned triangulation the stars are the given closed
cones. After subdivision the core consists of the simplices missing all
marked vertices. When the new closed stars lie in the interiors of the
old ones, the intervening regions are collars as in \cref{lem:star}.

\begin{lemma}[Cone and relative cone]\label[lemma]{lem:cone}
The inclusion $p:C\to D$ induces the identity below $s$, the quotient
$H\to H/L$ in degree $s$, and zero above $s$. More explicitly,
\[
 H_i(D)=
 \begin{cases}H_i(F)&i<s,\\ H/L&i=s,\\0&i>s,\end{cases}
 \qquad
 H_i(R)=
 \begin{cases}0&i\le s,\\L&i=s+1,\\H_{i-1}(F)&i>s+1.\end{cases}
\]
The connecting map $\delta:H_i(R)\to H_{i-1}(F)$ is injective in every degree.
\end{lemma}
\begin{proof}
The maps $H_i(E)\to H_i(C)$ are injective, with images $0,L,H_i(C)$
in the three respective ranges. Under $R_i=E_{i-1}$ with differential
$-b$, the connecting map sends $[y]$ to $[y]$ by \eqref{eq:diff}.
The exact sequence of $C\to D\to R$ gives the assertion.
\end{proof}

\subsection{Two consecutive degrees}
The distinction between the two middle perversities is easiest to
see in the boundary of a cone chain. We use the allowability test
of \cite[Definition 3.1]{HX} for the point stratification, with
$\bar m(n)=s-1$ and $\bar n(n)=s$. Both an $i$-chain and its boundary
must be allowable in their respective degrees. For perversity $\bar p$
a simplex of dimension $i$ can contain $v$ only for $i\ge n-\bar p(n)$.
At equality the coefficient $y$ of $v*y$ must be a cycle since
$b(v*y)=y-v*by$ has to avoid $v$. One degree later no such condition
remains. The following table records the cone coefficients, omitting
the common base $C_i$.
\begin{center}
\begin{tabular}{@{}lcccc@{}}
\toprule
Complex & $i\le s$ & $s+1$ & $s+2$ & $i>s+2$\\
\midrule
Lower middle & $0$ & $0$ & $Z_{s+1}$ & $C_{i-1}$\\
Upper middle & $0$ & $Z_s$ & $C_{s+1}$ & $C_{i-1}$\\
One-degree enlargement $D^-$ & $0$ & $Z_L$ & $Z_{s+1}$ & $C_{i-1}$\\
Truncation $D$ & $0$ & $Z_L$ & $C_{s+1}$ & $C_{i-1}$\\
\bottomrule
\end{tabular}
\end{center}
In the third row we have enlarged the lower complex only in degree
$s+1$. The fourth row retains the extra chains in the next degree
that fill $y-v*by$. The following sequence measures exactly what is
lost when these fillings are omitted.
For instance, on the torus suspension of \cref{sec:suspension}
a single subdivision takes $b_2(K^-)$ from $35$ to $215$ for equal
lines. The extra classes come from boundaries on the two links.

\statementroom{6}
\begin{prop}[The defect of a one-degree change]\label[proposition]{prop:defect}
Let $K^-$ be obtained by replacing $D_a$ by $D_a^-$ in
\eqref{eq:global}. There is a natural exact sequence
\begin{equation}\label{eq:defect}
0\longrightarrow \bigoplus_a B_s(F_a)\xrightarrow{\ \eta\ }
H_{s+1}(K^-)\longrightarrow H_{s+1}(K)\longrightarrow0,\qquad
\eta(by)=[y-v_a*by].
\end{equation}
In other degrees inclusion induces an isomorphism.
\end{prop}
\begin{proof}
The quotient is concentrated in degree $s+2$ and there it is the sum
of $C_{s+1}/Z_{s+1}\cong B_s$. An $(s+2)$-cycle of $K$ must have
$by_a=0$ for every cone coefficient. No term from the core, or from
another vertex, can cancel $v_a*by_a$. Thus the map on homology to the
quotient is zero. Its connecting map gives \eqref{eq:defect}.
Changing $y$ by a cycle changes the displayed representative by a
boundary already in $K^-$.
\end{proof}

\begin{remark}
The third row implements \cite[(3.5)]{Liu} by including all
representatives of $L$, including boundaries. We read the subtraction
in \cite[(3.6)]{Liu} as the kernel condition $\pi(y)\bmod L=0$
in degree $s+1$, leaving the higher coefficients unchanged.
This avoids choosing representatives or a complement to $L$.
For the point stratification the inclusion $K^-\to K$ fails to be a
quasi-isomorphism whenever there is a link. Indeed $2s\ge s+1$, and
the boundary of any $(s+1)$-simplex in the link is a nonzero chain,
so $B_s\ne0$. In particular, under this boundary test and kernel
interpretation the inclusion considered in \cite[Lemma 3.3]{Liu}
exists but fails to be a quasi-isomorphism. We prove duality directly
for the upper modification used in \cite[Theorem 3.12]{Liu}.

The choice of representatives matters. If one cones only a linear
section of $L$ in degree $s+1$
and retains $Z_{s+1}$ in degree $s+2$, its inclusion into $D$ has
contractible quotient $C_{s+1}/Z_{s+1}\xrightarrow{-b}B_s$. This is a
different modification. The kernel construction needs no section.
\end{remark}

\section{The diagonal and duality over the group ring}\label{sec:duality}

To extend the diagonal across a cone we must fill the link diagonal
in the tensor square of the truncated complex. The obstruction to
doing so is a single middle-dimensional tensor. Its vanishing leaves
a second question. Does the filling induce duality? Here the dimension
of $L$ becomes decisive.

\subsection{The middle obstruction}
For ordered simplicial chains let $\Delta$ denote the Alexander--Whitney
diagonal and $\tau(x\otimes y)=(-1)^{|x||y|}y\otimes x$.
Put $\aw=(1+\tau)\Delta/2$. This is a symmetric chain map homotopic to
$\Delta$. The two diagonals $\Delta$ and $\tau\Delta$
agree on vertices. After the homotopy has been chosen on proper faces
of a simplex $\sigma$, its defining equation on $\sigma$ asks for a
primitive of a positive-dimensional cycle in $C(\sigma)^{\otimes2}$.
This gives a homotopy supported on each simplex. We use the same
argument for different orderings. Tensor products in local computations
are over $\Q$.

Choose the fundamental cycle $z$ of the oriented link. For a homogeneous
tensor $w$ denote by $T_w$ evaluation in the first variable, so
$T_{x\otimes y}(\phi)=\phi(x)y$ over $\Q$.
\begin{lemma}[Filling the link diagonal]\label[lemma]{lem:obstruction}
The only possible obstruction to filling $(p\otimes p)\aw z$ in
$D\otimes D$ is the image of the middle diagonal in $(H/L)^{\otimes2}$.
It vanishes exactly when $L^{\perp_I}\subset L$. For a half-dimensional
$L$ this is equivalent to $L=L^{\perp_I}$. If the obstruction vanishes,
there is a symmetric $P\in(D\otimes D)_n$ with
\begin{equation}\label{eq:filler}
 bP=(p\otimes p)\aw z,
\end{equation}
and any two such choices differ by the boundary of a symmetric tensor.
\end{lemma}
\begin{proof}
By \cref{lem:cone} and the field K\"unneth formula,
$H_{2s}(D^{\otimes2})=(H/L)^{\otimes2}$ and $H_k(D^{\otimes2})=0$
for $k>2s$. Pair the projected diagonal with two functionals on $H/L$.
As the functionals vary, their lifts range over
$\Ann(L)\subset H^s(F)$, whose image under
cap product with $[F]$ is $L^{\perp_I}$, since
$I(\phi\cap[F],x)=\pm\phi(x)$ with a fixed convention-dependent sign.
The projected tensor therefore vanishes precisely when the
restriction of $I$ to $L^{\perp_I}$ vanishes, or equivalently when
$L^{\perp_I}\subset L$. Averaging a primitive with its graded flip
makes it symmetric. The same argument applied to the difference
of two fillings works because the homology in degree $n$ vanishes.
\end{proof}

On $T^2$ a line $L$ leaves a one-dimensional obstruction group,
but the projected class in it vanishes. At the opposite extreme,
taking $L=H$ kills the whole group. This also destroys any chance
of duality between $L^*$ and $H/L$, of dimensions two and zero.
The equality $L=L^{\perp_I}$ will give precisely the missing duality.

To see where the primitive enters, consider the zero-perversity cone
chains for the point stratification. They add just $v*z$ to the base
chains, since every top cycle of the connected oriented closed link
is a multiple of $z$. Sending $v*z$ to $P$ extends the base diagonal
uniquely up to homotopy relative to the base. We use this extension
only on the fundamental chain.

\begin{lemma}[Relative duality]\label[lemma]{lem:relative}
Suppose $L=L^{\perp_I}$. The image $\bar P$ of $P$ in $R\otimes D$
is a cycle and gives an isomorphism
\begin{equation}\label{eq:localdual}
 H^i(R)\xrightarrow{\ T_{\bar P}\ }H_{n-i}(D).
\end{equation}
\end{lemma}
\begin{proof}
The boundary of a lift of $\bar P$ recovers the original link
diagonal in one variable. Indeed, applying the differential to $P$
and using the K\"unneth decomposition gives
\begin{equation}\label{eq:connection}
 (\delta\otimes 1)[\bar P]=(1\otimes p)_*[\aw z]
 \quad\text{in }H_{n-1}(C\otimes D).
\end{equation}
Here we identify the first copy of $p(C)$ in \eqref{eq:filler} with
$C$ itself. There is no suspension of the
second factor. For $i>s+1$ the $(i-1,n-i)$ component is the usual
perfect link tensor. For $i=s+1$ the corresponding map
$H^*\to H/L$ is the cap isomorphism followed by projection, with
kernel $\Ann(L^{\perp_I})=\Ann(L)$, since $L=L^{\perp_I}$. Under $H_{s+1}(R)=L$, the map $\delta^*:H^*\to L^*$
is restriction. Equation \eqref{eq:connection} identifies
$T_{\bar P}\delta^*$ with the projected cap map. Since $\delta^*$ is
onto with precisely this kernel, $T_{\bar P}:L^*\to H/L$ is an
isomorphism. For $i\le s$ both
groups in \eqref{eq:localdual} vanish.
\end{proof}

\subsection{Conventions for the covering}
Write $\La=\Q\Ga$, $\overline{\sum a_g g}=\sum a_g g^{-1}$, and take
right modules. Use the chains of the pulled-back cover, with finite
support, and one lift of each basis element as a free $\La$-basis.
Over each closed cone the cover is trivial. Hence the cone computations,
including their chain homotopies, extend from $\Q$ to $\La$ there.
We keep the same symbols for lifted complexes when the coefficients are clear.

For two such complexes use the algebraic coinvariants
\[
 C_1\tensorG C_2=(C_1\otimes_{\Q}C_2)_{\Ga},
 \qquad [xg\otimes yg]=[x\otimes y].
\]
No completion is taken in this notation. For a complex $G$ define
the reversed dual in formal dimension $m$ by
\[
 (\DP_mG)_{m-p}=\Hom_{\La}(G_p,\La),\quad
 (\phi a)(x)=\bar a\,\phi(x),\quad
 d_{\DP}\phi=(-1)^{p+1}b^\vee\phi,\quad b^\vee\phi=\phi\circ b .
\]
For $w$ of degree $m$ use
$T_{[x\otimes y]}(\phi)=y\,\overline{\phi(x)}$ when $|x|=p$, zero
otherwise. Simultaneously translating $x,y$ leaves the expression
unchanged. Direct evaluation gives
\begin{equation}\label{eq:eval}
 T_{bw}\phi=T_w b^\vee\phi+(-1)^p bT_w\phi,\qquad
 T_{\tau w}|_{G_p^\vee}=(-1)^{p(m-p)}T_w^*|_{G_p^\vee}
\end{equation}
for a square tensor in dual bases. Indeed the right action on the dual
makes precomposition by any matrix $J$ act in dual coordinates by the
conjugate transpose $J^*$. In particular a cycle gives a chain
map $\DP_mG\to G$. If $w-w'=bQ$, then
$H\phi=(-1)^pT_Q\phi$ satisfies $T_w-T_{w'}=bH+Hd_{\DP}$.
These conventions give $T_{(J\otimes J)w}=JT_wJ^\vee$.

\subsection{Gluing}
The relative fundamental chain $m$ of $M$ orients the link cycles
by $bm=\sum_a z_a$. To cancel their contributions on the cover, we
take both faces of each diagonal term in the same lifted simplex,
and both factors of each filling in the same lifted cone. Changing a
shared lift acts diagonally and hence has no effect in the coinvariants.
Thus
\begin{equation}\label{eq:globalu}
 u=\aw m-\sum_a P_a\quad\in (K\tensorG K)_n
\end{equation}
means a sum over the simplices downstairs with the indicated shared lifts.
It is symmetric and closed by \eqref{eq:filler}.

\begin{prop}[Duality on the cover]\label[proposition]{prop:global}
The evaluation $T=T_u:\DP_nK\to K$ is a chain homotopy equivalence
over $\La$.
\end{prop}
\begin{proof}
Write $D_\dd=\bigoplus D_a$ and $R_\dd=\bigoplus R_a$.
Compare the degreewise split short exact sequences
\[
\begin{CD}
0@>>>\DP_n R_\dd@>>>\DP_n K@>>>\DP_n C_M@>>>0\\
@. @VV{-T_{\bar P}}V @VV{T_u}V @VV{\mathrm{cap}_m}V @.\\
0@>>>D_\dd@>>>K@>>>C(M,\dd M)@>>>0 .
\end{CD}
\]
A cochain zero on the core kills the first term of \eqref{eq:globalu}.
Projection of the output modulo $D_\dd$ kills every $P_a$ and makes the
core diagonal relative in its second variable. This proves commutativity.
The left map is a sum of the equivalences of \cref{lem:relative} extended
from the field. The right map is Poincar\'e--Lefschetz duality with the
pulled-back local system, in the convention \eqref{eq:eval}. A block proof
with control is given in \cref{lem:blocks}. The long exact sequences
give the middle quasi-isomorphism. Its mapping cone is a bounded
acyclic complex of projectives, so it contracts by successively
splitting the surjection onto the lowest remaining projective term.
\end{proof}

\begin{definition}[Odd higher signature]\label[definition]{def:index}
Extend coefficients to $A=\A$. Declare the chosen free bases orthonormal
and identify dual coordinates with chain coordinates. Put
\begin{equation}\label{eq:signature}
 \begin{gathered} B=b+b^*,\qquad S|_{K_p}=\ip^{p(p-1)+s}T,\\
 U=(B+S)(B-S)^{-1}\big|_{K_{\ev}},\qquad
 \Sign_\Ga(X,\LK,f)=[U]\in K_1(A).\end{gathered}
\end{equation}
\end{definition}

The group-ring contraction extends as an identity of finite matrices,
without a flatness assumption. Equations \eqref{eq:eval} give
$T^*=(-1)^{p(n-p)}T$ on degree $p$ and
$Tb^*+(-1)^p bT=0$. The phases make $S$ self-adjoint and
$bS+Sb^*=0$. Thus $B\pm S$ are invertible by
\cite[Lemmas 3.4--3.5]{HR1}, or by the argument in \cref{lem:gap}.
Both interchange parity. The quotient in \eqref{eq:signature} is
invertible. We do not require it to be unitary.

We will use \cite[Theorem 4.3]{HR1} in the following sufficient form.
If $J$ is a chain homotopy equivalence and $(J\otimes J)u-u'=bQ$,
the two signatures agree. Since $bQ$ is symmetric we take
$Q$ symmetric by averaging it with $\tau Q$. Then \eqref{eq:eval} supplies the required
homotopy after extension to $A$. Explicitly, put
$\widetilde H|_{K'_p}=\ip^{p(p-1)+s}(-1)^pT_Q$.
In fact $\widetilde H^*=-\widetilde H$. For $m=n+1$ the coefficient
$c_p=\ip^{p(p+1)+s}$ of $T_Q$ satisfies
$(-1)^p\overline{c_{m-p}}=-c_p$, so the claim follows from
\eqref{eq:eval}. Write $a_p=\ip^{p(p-1)+s}$. Since
$c_p=(-1)^p a_p$ and $c_{p+1}=-a_p$, multiplying the first identity
in \eqref{eq:eval} by $a_p$ gives
$JSJ^*-S'=b'\widetilde H-\widetilde H(b')^*$.
This proves independence of the
choice of $P$ and of the basis, since in new coordinates the tensor
transforms by congruence. Reversing orientation negates $u$ and
replaces $U$ by its inverse.

\section{Subdivision and maps of pairs}\label{sec:finite}

Subdivision moves the link and changes the diagonal. We compare
the two links across the annulus between their stars, then compare
the diagonals by a homotopy carried by the old simplices. Keeping
these operations local will matter when we iterate subdivision in
\cref{sec:control}.

\begin{lemma}[The subdivided star]\label[lemma]{lem:star}
Let $U_a=v_a*F_a$ be a closed star, and let $U'_a=v_a*F'_a$ be its
closed star after subdivision, contained in the interior of $U_a$.
Transport $L_a$ along the end. Ordinary subdivision induces a map
$J:K\to K'$ and a chain equivalence $D_a\to D'_a(U_a)$, where
$D'_a(U_a)$ includes the annulus between the two links.
\end{lemma}
\begin{proof}
In each coarse cone simplex the cones of the fine simplices incident
to $v_a$ partition its directions. Intersecting their rays with the
opposite coarse face gives a triangulation of that face. On a fine
link face with vertices of radial heights $t_i>0$, central projection
replaces barycentric weights $a_i$ by $a_it_i/\sum_k a_kt_k$.
The projected vertices are affinely independent since coning the face
gives a linear simplex. Thus projection is a homeomorphism onto the
simplex they span, preserving the orientation
induced by coning. These identifications
agree on common faces. They identify the link map on coefficients
with subdivision on the projected link. In particular the terms of
$J(v_a*y)$ incident to $v_a$ are $v_a*y'$ with $by'=0$ and $[y']\in L'_a$
if $y\in Z_{L_a}$. All other terms are regular. Higher cone coefficients
are unrestricted. Subdivision of a simplex missing $v_a$ cannot meet $v_a$.

The region between the two radial sections is a collar, by linear
interpolation of the two positive radial heights along each ray. Its inner boundary
inclusion is a homotopy equivalence. Gluing along that entire boundary,
or taking the quotient by $D(F'_a,L'_a)$, shows that the inner cone
computes $H_*(D'_a(U_a))$. The outer boundary maps to this homology
by the quotient of \cref{lem:cone} under radial transport. Identify
the outer homology by ordinary subdivision. Both outer maps are onto
and have the same kernel in degree $i$, namely $0$ for $i<s$, $L_a$
for $i=s$ and $H_i(F_a)$ for $i>s$. Since $J_*$ intertwines them, it
is an isomorphism on the two quotients. Splitting its acyclic cone
over $\Q$ in one lifted star gives the equivalence on all translates.
\end{proof}

Even for an edge, comparing diagonals requires a homotopy.
Let $e=[0,1]$, $g=[1,2]$ subdivide $[0,2]$. The unaveraged
diagonals satisfy
\[
 \Delta_{\rm new}J[0,2]-(J\otimes J)\Delta_{\rm old}[0,2]
     =b(e\otimes g)\ne0 .
\]
Thus ordinary naturality for simplicial maps does not justify strict
commutation with the subdivision operator.
\begin{prop}[Compatibility with subdivision]\label[proposition]{prop:sd}
For every compatible subdivision $J$ is a chain homotopy equivalence over
$\La$, and there is a symmetric tensor $Q$ with
\begin{equation}\label{eq:compare}
 u'-(J\otimes J)u=bQ .
\end{equation}
\end{prop}
\begin{proof}
First assume strict containment as in \cref{lem:star}. Filter $K$ by
$\bigoplus D_a$ and $K'$ by $\bigoplus D'_a(U_a)$. On the quotient we
have ordinary relative subdivision of the old core. This is a chain
equivalence, so the conclusion on complexes follows from \cref{lem:star}
and the split exact sequences.

On the old core choose a symmetric homotopy carried by each subdivided
simplex,
\[
 \aw_{\rm new}J-(J\otimes J)\aw_{\rm old}=bH+Hb .
\]
Such a homotopy exists because the two maps agree on vertices and
the tensor square of each subdivided simplex has no positive homology.
Write $c_a$ for the fundamental chain of the added collar with
$bc_a=z'_a-Jz_a$. The new core chain is $Jm+\sum c_a$. Hence
\[
 u'-(J\otimes J)u-bH(m)
 =\sum_a\left(H(z_a)+\aw_{\rm new} c_a-P'_a+(J\otimes J)P_a\right).
\]
Each parenthesis is closed by substitution. It lives in the tensor
square of a single subdivided old star before passage to coinvariants.
Its degree is $2s+1$ and that tensor square has homology only up to
$2s$, by \cref{lem:star}. Average a primitive with its graded flip in this
same carrier and translate it equivariantly. This proves \eqref{eq:compare}.

The ray argument defines $J$ even when the two stars have common
boundary points. In this case one barycentric subdivision of the finer
mesh puts the new closed star inside both open stars, since every
vertex of a flag through $v_a$ has positive $v_a$-coordinate. The
further subdivision map and its composite with $J$ are therefore
equivalences by the first case, so $J$ is an equivalence as well.

To descend the tensor identity, observe that the further equivalence
induces an equivalence on the diagonal coinvariants of tensor squares
by tensoring its equivariant inverse and homotopies. The difference in
\eqref{eq:compare} already bounds before the extra subdivision.
A common PL refinement now compares any two compatible triangulations.
\end{proof}

\begin{prop}[Oriented maps of pairs]\label[proposition]{prop:pairs}
Suppose $h:(M,\dd M)\to (N,\dd N)$ is an orientation-preserving
homotopy equivalence of pairs, matching components of the boundary by
homotopy equivalences carrying $L_a$ onto $L'_{h(a)}$. Extend it conically
to $\hat h:X\to X'$. If $f\simeq f'\hat h$, the two higher signatures agree.
\end{prop}
\begin{proof}
Orientation preservation means relative degree $+1$ on each matched
component. Take a simplicial approximation $g$ of pairs after a finite
subdivision of $M$. Cone the subdivided boundary directly to the same
vertices. This is the non-strict case of \cref{prop:sd}. The conical
extension $\hat g$ is homotopic to $\hat h$. The homotopy
$f\simeq f'\hat g$ identifies the source cover with the pullback
and gives an equivariant lift $\widetilde g$. Link maps preserve
the truncations. In the sequences with subcomplex $D_\dd$ and
relative core quotient, the end maps are equivalences by the cone
formula and homotopy invariance with local coefficients, respectively.

On ordinary chains $g_\#m=m'$ by relative degree, since there are no
$(n+1)$-chains or boundary $n$-chains. Degenerate images count zero.
Choose $H$ with $\aw_{N} g_\#-(g_\#\otimes g_\#)\aw=bH+Hb$ by filling in
the tensor square of each image simplex, including lower-dimensional
images. On each source lift use the single image lift as carrier. In
the diagonal coinvariants all translates of a target simplex give
the same diagonal, so the signed multiplicities add to one even when
several source simplices fold onto it. This gives
\[
 \aw_{N}m'-(\widetilde g_\#\otimes\widetilde g_\#)\aw m
     =bH(m)+\sum_a H(z_a)
\]
in the lifted notation. Each lifted source cone maps into a single
lifted target cone. In those lifts $g_\# z_a=z'_{h(a)}$ by the
boundary identity. Hence
$H(z_a)-P'_{h(a)}+(\widetilde g_\#\otimes\widetilde g_\#)P_a$
is closed and bounds there by \cref{lem:obstruction}, before passage
to coinvariants. We may symmetrize the total homotopy tensor by
averaging with its graded flip, since its boundary is symmetric.
Apply \cite[Theorem 4.3]{HR1}.
\end{proof}

\begin{remark}
This also treats oriented stratified equivalences whose maps, inverse
and homotopies preserve the regular parts and match the vertices throughout.
Indeed regular parts then have proper homotopy inverse maps. In a
punctured end, project the image of a sufficiently small source section
to the target link. Compactness of the homotopy parameter permits a
common smaller section, so the resulting end maps are inverse up to
homotopy. Retracting the regular parts to truncated cores and straightening
on collars gives maps of pairs inducing these boundary maps. The core
maps and boundary maps are equivalences, hence so are the maps of
CW pairs. The straightened conical extensions are homotopic as ordinary
maps to the originals, since the remaining extensions take values in
contractible target cones. We assume preservation of the transported
markings in this argument.
\end{remark}

\section{Cutting and the double}\label{sec:cut}

When $P=M_1\cup_F M_2$ is cut and the two sides are capped, each
piece of $P$ occurs twice in the proposed identity, with opposite
orientations. Folding the two capped sides and $-P$ onto their common
pieces makes this cancellation visible. If $m_i$ are the fundamental
chains and $P_F$ fills the diagonal of the cut, we obtain
\[
 (\aw m_1-P_F)+(\aw m_2+P_F)-\aw(m_1+m_2)=0
\]
after folding. To obtain a null-bordism we must also identify
the fold kernel with the reversed dual of the target. We isolate this
step so that the same argument applies to the boundary of a pair.
The construction of the class on $X$ resumes in \cref{sec:control}
and is independent of this section.

\begin{lemma}[A criterion for a null-bordism]\label[lemma]{lem:fold}
Let $(V,u_V)$ be a finite free symmetric complex of dimension $n$ over
$\La$ as in \cref{prop:global}. Let $j:V\to U$ be a degreewise split
surjective chain map to a finite free complex and put $N=\ker j$. Suppose
\begin{equation}\label{eq:fold}
 (j\otimes j)u_V=0,\qquad
 F=T_{u_V}j^\vee:\DP_n U\longrightarrow N
 \quad\text{is a quasi-isomorphism}.
\end{equation}
Then the signature of $V$ over $A$ vanishes.
\end{lemma}
\begin{proof}
\proofpart{The relative equivalence}
The first identity puts the image of $F$ in $N$. To realize $V$
as a boundary we use the algebraic mapping cylinder
$Z=U\oplus V\oplus V[1]$, with inclusions $k,i$ into the first
two terms and degree-one map $h$ into the third. Its differential
and retraction satisfy
\[
 bh(v)=i(v)-kj(v)-h(bv),\qquad
 \rho k=1,\quad \rho i=j,\quad \rho h=0 .
\]
Thus $\rho:Z\to U$ is a chain homotopy equivalence. In fact after changing
$i(v)$ to $i(v)-kj(v)$ the extra summands form an identity cone.
In tensor formulas use the Koszul sign for a map in the second factor.
Set
\begin{equation}\label{eq:cyl}
 G=h\otimes i+kj\otimes h,\qquad
 w=\tfrac12(1+\tau)G u_V\in (Z\tensorG Z)_{n+1}.
\end{equation}
Then $bG+Gb=i\otimes i-kj\otimes kj$, so $bw=(i\otimes i)u_V$.
Let $\lambda:Z\to Z/iV$ be the quotient. We must check the relative
equivalence of $\lambda T_w$.

For $\phi\in\Hom_\La(U_p,\La)$ direct evaluation gives
\begin{equation}\label{eq:cyleval}
 \lambda T_w\rho^\vee\phi=(-1)^p\lambda h F\phi .
\end{equation}
Indeed $\rho h=0$ eliminates the first term of $G$ and the second
term contributes $(-1)^p$. On the symmetric tensor $u_V$ the flipped
formula is $(i\otimes h+h\otimes kj)u_V$, with the same evaluation
since $\rho i=j$. In $Z/iV$ the subcomplex $\lambda hN$ is $N[1]$.
The factor $(-1)^p$ in \eqref{eq:cyleval} converts the differential
$(-1)^{p+1}b^\vee$ to the shift $-b$, since the sign changes when
$p$ increases by one. The quotient by $\lambda hN$ is the cone of
$-j:V/N\to U$, hence contractible. Thus \eqref{eq:cyleval} is a
quasi-isomorphism. Since $\rho^\vee$ is an equivalence, $\lambda T_w$
is one as well, by splitting bounded acyclic projective cones over
$\La$. The homotopies extend to $A$.

Take the orthogonal sum metric. Then $i$ is isometric, $P=ii^*$,
$PbP=bP$, and $\lambda$ identifies with projection onto the complement.
By \eqref{eq:eval} and symmetry, on degree $p$,
\[
 T_w b^*+(-1)^p bT_w=iT_{u_V}i^*,\qquad
 T_w^*=(-1)^{p(n+1-p)}T_w .
\]
The first identity gives the boundary and has range in $iV$.
The second identifies the reverse relative map $T_w\lambda^*$ with
the signed dual of $\lambda T_w$, also an equivalence by dualizing
the inverse data.
Here we use the subcomplex condition $PbP=bP$ from the paragraph
preceding \cite[Definition 7.2]{HR1}. The displayed test in item (i)
there has $Pb$ on the right. The condition needed for the quotient
map to be a chain map is $(1-P)bP=0$.

\proofpart{Vanishing of the boundary signature}
We give the odd-dimensional bordism argument of
\cite[Theorem 7.6]{HR1} in these conventions. Put $C=Z/iV$, write
$b_C$ for its differential, and abbreviate $T=T_w$. On
$G_p=Z_p\oplus C_{p+1}$ use, for $-1\le t\le0$,
\[
 d_t=\begin{pmatrix}b&0\\t\lambda&-b_C\end{pmatrix},
 \qquad R|_{G_p}=
 \begin{pmatrix}0&T\lambda^*\\(-1)^p\lambda T&0\end{pmatrix}.
\]
Degrees $-1$ and $n+1$ are allowed, paired with one another.
The two displayed identities for $T$ and $\lambda i=0$ give
$R^*=R$ and $R d_t^*+(-1)^p d_tR=0$ on $G_p$.
Filter $G$ by the second summand and its reversed dual by the
dual of the first summand. The two graded maps of $R$ are the
relative equivalences just proved, with the indicated shift signs.
Thus $R$ is a duality for every $t$. The phased signature quotients
vary continuously since the differentials and dualities do.

At $t=-1$ the inclusion $e(v)=(iv,0)$ is an equivalence, since
its quotient is the shifted cone of an isomorphism. With
$Q=\diag(T,0)$ direct multiplication gives on $G_p$
\[
 eT_{u_V}e^*-R=Qd_{-1}^*+(-1)^p d_{-1}Q .
\]
After applying the degree phases of \cref{sec:duality},
\cite[Theorem 4.3]{HR1} identifies the signature at $t=-1$ with
that of $V$. At $t=0$ the differential is block diagonal and the
phased duality is off diagonal. Conjugating the numerator by
$\diag(e^{\ip u},1)$ for $0\le u\le\pi$ while keeping the denominator
fixed takes the quotient to the identity. This proves vanishing and
uses only the subcomplex, boundary, symmetry and relative equivalence
conditions checked above.
\end{proof}

\begin{theorem}[Cutting formula]\label{thm:cut}
Suppose a closed oriented PL manifold $P^n$ is the union of two compact
codimension-zero submanifolds $M_1,M_2$ along their whole common boundary
$F$. Components disjoint from $F$ are allowed. On each component
of $F$ assume a rational middle Lagrangian exists and fix one.
Let $g:P\to B\Ga$ have a chosen null-homotopy on each component of $F$.
Cone both sides
using these same extensions and the same Lagrangians, and call the results
$(X_j,g_j)$. Then
\begin{equation}\label{eq:cut}
 \Sign_\Ga(P,g)=\Sign_\Ga(X_1,\LK,g_1)+\Sign_\Ga(X_2,\LK,g_2).
\end{equation}
\end{theorem}
\begin{proof}
The two sides use the same triangulation, order and lifts on the
cut. With $D=\bigoplus D_a$ for the caps and $C_P=C_*(P)$ on the
cover, the fold is given by
\[
 U=C_P\cup_{C(F)} D,\qquad V=K^{(1)}\oplus K^{(2)}\oplus C_P,\qquad
 j(x_1,x_2,y)=x_1+x_2+y\quad\text{in }U ,
\]
where $K^{(j)}$ denotes the chain complex of $X_j$ in this proof.
The map is split surjective in each degree by the simplex and cap bases.
Choose the primitive $P_F$ for the orientation induced from $M_1$.
Writing $m_1,m_2$ for the two fundamental chains, the three components
of $u_V$ are
\[
 \aw m_1-P_F,\qquad \aw m_2+P_F,\qquad -\aw(m_1+m_2).
\]
The shared null-homotopies identify the lifts on the caps. Thus
the images sum to zero as tensors in the same coinvariant space.

It remains to check the second condition of \cref{lem:fold}.
Projection onto the last coordinate gives a short exact sequence
$0\to D\to N\to C_P\to0$, where $d\mapsto(d,-d,0)$, since the
first two images meet precisely in $D$ and $C_P=C(M_1)+C(M_2)$.
The comparison with the dual sequence is
\[
\begin{CD}
0@>>>\DP_n(D/C(F))@>>>\DP_n U@>>>\DP_n C_P@>>>0\\
@. @VV{-T_{\bar P_F}}V @VV{T_{u_V}j^\vee}V @VV{-T_{\aw[P]}}V @.\\
0@>>>D@>>>N@>>>C_P@>>>0 .
\end{CD}
\]
On the left, a cochain vanishing on $C_P$ sees precisely the two opposite
cap tensors. On the right, projection sees the negative manifold tensor.
The outer maps are equivalences by \cref{lem:relative} and ordinary
duality. Thus \cref{lem:fold} applies. Additivity under orthogonal direct
sum and reversal of the third orientation give \eqref{eq:cut}.
\end{proof}

\begin{cor}[Double formula]\label[corollary]{cor:double}
Equation \eqref{eq:doublemain} holds for every choice of $\LK$.
\end{cor}
\begin{proof}
The disjoint closed cones are a subpolyhedron. Contract the restriction
of $f$ on each to a common value in the path-connected space $B\Ga$ and
extend the homotopy by the homotopy extension property. Apply
\cref{thm:cut} to the double with the resulting $f_D$ and constant cap
extensions. The second capped half has constant classifying map. Its
signature is extended from $K_1(\C)=0$. This proves the formula and
shows that the value on the right is independent of the homotopy used.
\end{proof}

In particular, for the index in \cref{prop:pairs} it suffices to
match the oriented pairs over $B\Ga$. Transport the source markings
by the boundary equivalences, which preserve the intersection forms.
Apply that proposition with the transported markings and then
\cref{cor:double} to replace them by any target markings. The actual
map of truncated chains still uses matched markings.

\begin{cor}[Resolved bordisms]\label[corollary]{cor:bord}
Suppose a compact oriented PL $(n+1)$-manifold with corners $W$ has
horizontal faces the cores of $-X_0$ and $X_1$. Its remaining faces are
PL bundles of closed connected oriented links over compact one-manifolds,
meeting the horizontal faces at their end fibers. These fibers form the
entire common boundary of the horizontal and vertical parts and are
all the corners of $W$. Assume a map $W\to B\Ga$
factors on each vertical face through its base, with the induced constant
cap extensions on the horizontal faces. Suppose each end fiber and a
fiber of each circle bundle admit rational Lagrangians. Then the two
horizontal signatures agree.
\end{cor}
\begin{proof}
The PL boundary is a closed oriented manifold decomposed along the
corner fibers. The ordinary signature of the whole
boundary over $A$ is zero by the pair argument at the end of
\cref{lem:fold}. Here the pair tensor is the symmetrized
diagonal on a relative fundamental chain, whose differential is the
boundary tensor, and relative duality is Poincar\'e--Lefschetz duality.
By \cref{thm:cut}, it remains to account for the vertical pieces.
Each capped interval bundle contributes zero because its map factors
through an interval. A circle bundle can have monodromy preserving
no Lagrangian. Cutting it along two fibers reduces it to the interval
case twice. Only the two copies of each cut fiber need matching
markings, and such choices exist since all fibers are PL homeomorphic.
\end{proof}

This completes the proof of \cref{main:C}. In the double argument
the map on the entire second capped half is constant. A constant
restriction to a single section would give no reason for its index
to vanish. The hypotheses on the vertical faces play the same role
in \cref{cor:bord}.

\section{Uniform contractions at the mesh scale}\label{sec:control}

We now need contractions whose norms stay bounded as their supports
shrink. Ordered midpoint subdivision achieves both goals near a tip
for different reasons. The ordered link repeats, so the matrices
and primitives can be chosen once. The star shrinks radially, so
these fixed matrices act over shorter and shorter distances in $X$.
On the core the corresponding estimates come from dual cells and a
filtration of bounded length.

Equip each component of $X$ with a fixed piecewise Euclidean length
metric and separate distinct components by a common distance greater
than all component diameters. Each basis vector carries a label in $X$.
The \emph{propagation} of a matrix is the supremum of the distances
between labels at its nonzero entries. At sufficiently fine levels
we use the same estimates on the cover with lifted labels. Constants
may depend on the initial triangulation, markings and local bases.

\subsection{Ordered subdivision}
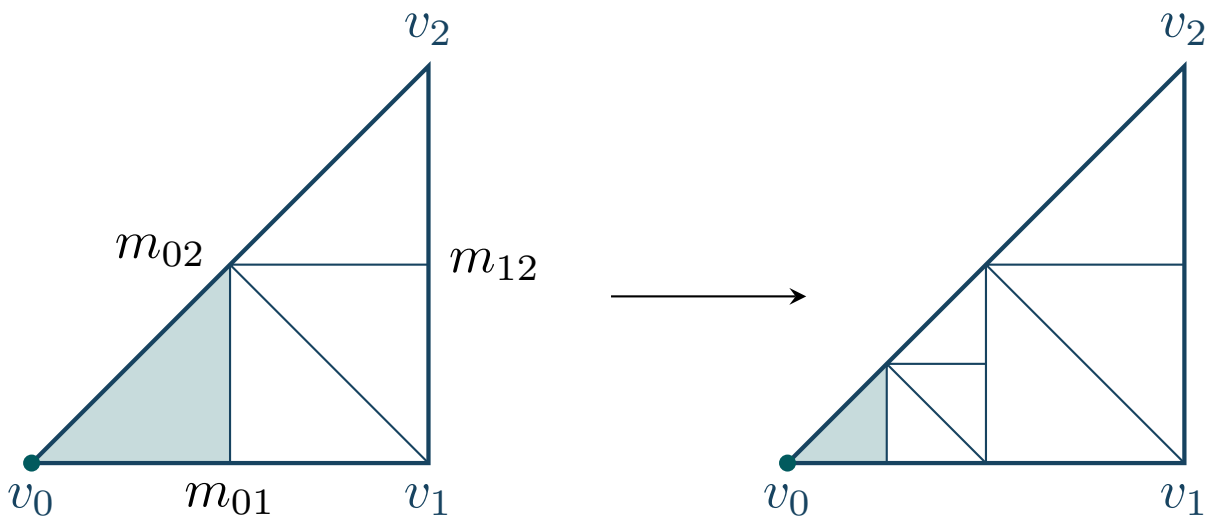
\begin{figure}[ht]
\centering
\begin{tikzpicture}[x=1.05cm,y=1.05cm,font=\small,>=stealth]
\foreach \shift/\h in {0/1.25,5/.625}{
\begin{scope}[xshift=\shift cm]
\fill[sea!22] (0,0)--(\h,0)--(\h,\h)--cycle;
\draw[ink,thick] (0,0) node[below] {$v_0$}--(2.5,0) node[below] {$v_1$}--(2.5,2.5) node[above] {$v_2$}--cycle;
\draw[ink] (1.25,0)--(1.25,1.25)--(2.5,1.25) (1.25,1.25)--(2.5,0);
\fill[sea] (0,0) circle (1.6pt);
\end{scope}}
\node[left] at (1.23,1.34) {$m_{02}$};
\node[below] at (1.25,0) {$m_{01}$};
\node[right] at (2.5,1.25) {$m_{12}$};
\draw[->] (3.65,1.05)--(4.88,1.05);
\begin{scope}[xshift=5cm]
\draw[ink,thin] (.625,0)--(.625,.625)--(1.25,.625) (.625,.625)--(1.25,0);
\end{scope}
\end{tikzpicture}
\caption{An ordered reference triangle. The shaded star at $v_0$
shrinks by a factor of two at each step. On the right only the
subdivision inside the previous star is shown.}\label{fig:mesh}
\end{figure}

Use a compatible initial triangulation as in \cref{sec:trunc}.
Order its vertices globally, with each singular vertex first in its star. In an ordered simplex $[v_0,\ldots,v_k]$, the next vertices are
$m_{ab}=(v_a+v_b)/2$ with $a\le b$. A simplex in the subdivision is a
chain of nested intervals $[a,b]$, ordered by inclusion. Orders on common
faces agree. To iterate, let $r$ be the current global rank function.
A new vertex has unique endpoints $u\le w$ (equal for a retained
vertex). Order all new vertices lexicographically by
\[
 \big(r(w)-r(u),\,r(u),\,r(w)\big).
\]
Strict interval inclusion increases the first coordinate. This gives
a global linear extension, even for faces with gaps in the old ranks.
Every new simplex is already a chain, so any extension has the same
restriction to it. Induction gives identical subsequent simplices,
local orders and diagonals for all extension choices. This is the
subdivision of \cite[Definition 2.33]{Liu}.
Write $\mathcal T_j$ for level $j$ and $h_j=2^{-j}$.
\Cref{fig:mesh} illustrates the rule in dimension two.

\begin{lemma}[Mesh, incidence and shrinking stars]\label[lemma]{lem:mesh}
In dimension $n$ the mesh is at most $Ch_j$, every top simplex has
volume at least $c h_j^n$, and the number of simplices meeting any
ball of radius $Rh_j$ is bounded in terms of $R$ independently of $j$.
At a singular vertex the closed star is the image of its initial star
by radial dilation of ratio $h_j$ in the simplicial cone coordinates
of that initial star.
\end{lemma}
\begin{proof}
In dimension one the rule bisects the edge. In dimension $k\ge2$
cone the subdivided facets missing the first and last vertices to
$m_{0k}$. A ray from $m_{0k}$ through a different point with weights
$(t_i)$ exits through the facet missing $v_0$ if $t_0\le t_k$ and
through the one missing $v_k$ if $t_k\le t_0$. The common case
is their intersection. Induction gives precisely the maximal flags
ending at $[0,k]$. On any face with index set $I$ the surviving
midpoints have both endpoints in $I$. Every interval flag on $I$
extends to a full flag by inserting missing endpoints successively.
This proves face compatibility.
In the reference simplex with vertices $0,e_1,e_1+e_2,\ldots,
e_1+\cdots+e_n$, a maximal flag starts with a singleton and adds one
index at the left or the right at every step. Its successive midpoint
increments are distinct signed coordinate vectors divided by two.
Thus each ordered child is congruent to a half-scale copy of the ordered
parent in this metric. Transfer to each original simplex by its single
fixed affine map. This gives both metric bounds without multiplying a
distortion constant at each level.

In a fixed finite Euclidean polyhedron the $n$-volume of a ball of radius
$t$ is at most $C' t^n$ at small scale. For example embed the finite
complex linearly in Euclidean space, bound the ambient radius by the
intrinsic one times a fixed constant, and sum over the finitely many
original top simplices. Every top simplex meeting the ball in question lies in
a ball of radius $(R+C)h_j$. Disjoint interiors and the volume lower
bound give the count, including faces by finite dimension. A flag
containing the first vertex has intervals $[0,b]$ only. This proves the
star statement and preserves the order at the vertex.
\end{proof}

For regular basis vectors use simplex barycenters as labels. For each
$Z_{L_a}$ fix a rational basis on the initial link and transport it by
the dilation. Use simplex bases for the other coefficient groups and
label all coned vectors by the apex. The dual bases have the same labels.
Use the same primitives on the repeated ordered stars. More generally,
we allow a fixed finite list of local models, including the changes
between incident bases and the homotopies comparing the models.
The constants may depend on this list. For variations under assumed
uniform bounds see \cref{rem:variable}.

\subsection{A filtered contraction}
To assemble local contractions we use a filtration whose length is
independent of the mesh. This keeps the correction in \eqref{eq:filtered}
of bounded degree even as the number of summands grows. In this
section a family is \emph{controlled at scale $h_j$} if its norms
are bounded and its propagation is at most $Ch_j$.
All norms are computed in the indicated orthonormal bases. A matrix
with at most $d$ entries in each row and column and entry norms at most
$M_0$ has norm at most $dM_0$, also after representing $A$ faithfully.

\begin{lemma}[Contractions along a finite filtration]\label[lemma]{lem:filter}
Suppose a family of split filtered complexes has at most $\ell+1$
filtration levels. Split each filtration by partitioning the given
labelled orthonormal basis, retaining its labels. Suppose the
differential $d=d_0+N$ is controlled at scale $h_j$, where $d_0$ is
the diagonal part and $N$ strictly lowers filtration. If the graded
pieces have contractions controlled uniformly in the summand and
the level at that scale, then so does the whole family.
\end{lemma}
\begin{proof}
If $a$ is the direct sum of the graded contractions, its defect
$P=da+ad-1=Na+aN$ strictly lowers filtration and commutes with $d$.
Thus $P^{\ell+1}=0$, and correcting $a$ by the finite geometric
series gives the contraction
\begin{equation}\label{eq:filtered}
 A_0=a\sum_{k=0}^{\ell}(-P)^k .
\end{equation}
For instance if $\|a\|\le C_a$ and $\|N\|\le C_N$, its norm is at most
$C_a\sum_{k=0}^{\ell}(2C_a C_N)^k$. If each of $a,N$ has propagation
at most $r$, the propagation is at most $(2\ell+1)r$.
\end{proof}

Here and below a controlled contraction of $\Cone(J)$ gives controlled
inverse data. In the convention
$d_{\Cone}=\left(\begin{smallmatrix}d'&J\\0&-d\end{smallmatrix}\right)$
write the contraction as
$\left(\begin{smallmatrix}a&c\\R&e\end{smallmatrix}\right)$. The
bottom left equation gives $dR=Rd'$, and the diagonal equations are
\[
 1-JR=d'a+ad',\qquad RJ-1=de+ed .
\]
Conversely, suppose we have controlled inverse data. Setting $c=0$
in the block matrix gives an operator $H$ satisfying
$d_{\Cone}H+Hd_{\Cone}=1+P$, where only the upper right block of $P$
can be nonzero. As $P^2=0$, the correction $H(1-P)$ contracts the
cone. Thus both composition and passage to a controlled homotopic
map preserve the cone estimate.
For the latter assertion the two cones are also related by a triangular
change of coordinates with off-diagonal entry the homotopy, up to sign.

\begin{lemma}[Manifold blocks]\label[lemma]{lem:blocks}
Let $M_j$ be triangulated compact oriented PL $n$-manifolds with
boundary, with mesh $O(h_j)$ and uniformly bounded numbers of simplices
in every closed simplex star. Use simplex bases with labels in the
corresponding simplices. The cap map given by the symmetrized diagonal
\[
 \DP_n C(M_j)\longrightarrow C(M_j,\dd M_j)
\]
has a mapping cone contraction controlled at scale $h_j$. The same
conclusion holds for ordinary relative subdivision if each old simplex
is cut into a uniformly bounded number of simplices under these same
old mesh and star bounds. No lower volume or angle bound is required.
\end{lemma}
\begin{proof}
\proofpart{Relative subdivision}
For relative subdivision, filter its mapping cone by the dimension of
the old carrier, omitting simplices in the relative subcomplex. A graded
piece is a direct sum over old $k$-simplices of the cones of
\[
 \Q[k]\longrightarrow C(\text{subdivided }\sigma,\text{subdivided }\dd\sigma)
\]
sending the generator to the relative fundamental chain. Each is
contractible and only finitely many incidence matrices occur. Fix
one rational contraction of each type. It is supported in the old
simplex. The off-diagonal differential is controlled by the incidence
bounds. Apply \cref{lem:filter} with $\ell\le n$. The proof works on
a cover by doing everything first in a single lift of each cell.

\proofpart{Dual cells and their orientations}
For duality pass once to the barycentric subdivision of $M_j$. The
closed dual block $\mathfrak D(\sigma)$ of a $p$-simplex consists of flags
starting at $\sigma$ and their faces. It is the cone on the subdivided
link. For a boundary simplex the link is a ball, and the part of the
block on the boundary of the manifold is taken relative to that
boundary. In either case the block is a ball of dimension $n-p$
whose boundary is the union of the blocks of proper cofaces and,
when present, the boundary part. A maximal simplex has a point block.
These are the relative dual cells. Each block and its incident
simplices lie in a uniformly bounded star.

We explain the chain map and its signs. Let $l:\sd M_j\to M_j$ be
the last-vertex map, and let $m_j$ be the fundamental chain. The
unaveraged Alexander--Whitney cap map on $\sd m_j$ after $l^\vee$
sends $\sigma^\vee$ to the signed fundamental chain of $\mathfrak D(\sigma)$
modulo the boundary. Indeed a full flag contributes precisely when
the maxima of its first $p+1$ faces increase strictly through the
ordered vertices of $\sigma$. This forces a unique initial flag inside
$\sigma$. The remaining flag is the corresponding top simplex in the
dual block. Its coefficient is the orientation sign in $\sd m_j$.
The cap identity of \eqref{eq:eval} gives the boundary signs with
our reversed dual convention. In particular this map identifies the
dual basis with the cellular basis followed by block subdivision.
Filter the latter cone by block dimension. In the quotient one has
a direct sum of the ball calculations of the preceding paragraph.
More precisely, include the manifold boundary at every stage and
filter flags by $n-\dim\sigma$, where $\sigma$ is the least face
in a flag. Deleting that face lowers the filtration. Thus the graded
pieces are relative block complexes $C(\mathfrak D(\sigma),\partial \mathfrak D(\sigma))$.
The number of flags in a star is bounded, so this map has a controlled
cone contraction.

\proofpart{Returning to the symmetrized diagonal}
Finally compare the two diagonals on each original simplex, with
target $C(\sigma)\otimes C(\sd\sigma)$,
\[
 (l\otimes 1)\Delta_{\sd}\sd,\qquad
 (1\otimes\sd)\aw .
\]
They coincide on vertices. Fill the homotopy inductively in the indicated
tensor products. The procedure respects boundary faces. Evaluating
on $m_j$ and passing to the relative second factor removes the homotopy
on $bm_j$. This compares the block map with the desired cap followed
by relative subdivision. All homotopies use finitely many local matrices
per star. Each dual block lies in a contractible closed star and
lifts homeomorphically on each sheet. The block filtration and
simplex homotopies thus lift equivariantly with the same bounds.
The preceding inverse-data calculation completes the proof.
\end{proof}

We can now apply the two block estimates to the singular complex.
It is the \emph{mapping cones} of the comparison maps that contract,
since $K_j$ itself can have homology. Propagation is measured in $X$.
A matrix coupling opposite sides of a link can have small propagation
there even if its propagation in the rescaled link metric stays large.
\begin{theorem}[Uniform cone contractions]\label{thm:uniform}
In the bases above the differential $b_j$, duality
$T_j:\DP_n K_j\to K_j$, subdivision $J_j:K_j\to K_{j+1}$ and
a homotopy $T_{j+1}\simeq J_jT_jJ_j^\vee$ are controlled at scale $h_j$. Both
$\Cone(T_j)$ and $\Cone(J_j)$ admit contractions controlled at this
scale. The assertion holds over $\C$ and on the lifted complexes.
\end{theorem}
\begin{proof}
Each entry of the boundary, the diagonal and subdivision is determined
on a simplex or a single marked star. For the homotopy in
\cref{prop:sd} the carriers are one subdivided simplex or one subdivided
old star including the collar. There are finitely many such matrices
since we use a single subdivision step and the marked links repeat.
Choose all primitives by solving once for each type. The bound on row
and column counts follows from \cref{lem:mesh}. The labels in a carrier
are at distance $O(h_j)$.

For duality, the diagram of \cref{prop:global} gives a two-step
filtration of $\Cone(T_j)$. Its subcomplex is a sum of translates
of the finitely many local cones on the left of that diagram, while
the quotient is the manifold cone on the right. The splitting selects
subsets of the chosen bases. The local contractions and
\cref{lem:blocks} therefore combine by \cref{lem:filter} to give
the required estimate.

The same filtration for $\Cone(J_j)$ uses the old stars and their
subdivisions as in \cref{prop:sd}. Only finitely many star comparisons
of \cref{lem:star} occur, and the quotient is ordinary relative
subdivision. Each calculation lifts on one sheet because the cell and
closed-star carriers are contractible. Enlarging the constants for
finitely many coarse levels preserves the uniform estimates.
\end{proof}

\section{The localization representative and its index}\label{sec:loc}

A differential couples incident simplices, but the inverse in
\eqref{eq:signature} can couple simplices at opposite ends of $X$. A uniform
spectral gap lets us approximate all these inverses by one polynomial
at a given accuracy. We first establish the gap along the paths that
join successive levels. We then use the same approximation to compute
the index by compression on a single late slice.

For compact $X$ take a countable amplification of the atomic
representation on a countable dense set containing the basis labels
in the comparison at hand. When comparing with forms, include the
form representation before taking the amplification. This gives a
common separable very ample module $(\HH,\pi)$. An operator $T$ on $\HH$
has propagation at most $r$ if $\pi(f)T\pi(g)=0$ whenever
$d(\operatorname{supp}f,\operatorname{supp}g)>r$. On discrete bases
this agrees with the matrix definition of \cref{sec:control}.
The localization algebra $\CL(X)$ is
the uniform closure of bounded uniformly norm-continuous paths of
compact operators with propagation tending to zero. We use the
localization description of $K$-homology \cite{Yu,QR,DWW}. All finite
invertible blocks are extended by the identity on the complement.

\begin{lemma}[Uniform inverse estimate]\label[lemma]{lem:gap}
If the cone of $S:(K,-b^*)\to(K,b)$, reversing degrees in the source,
has a contraction of norm at most $C$, then
$\|(B\pm S)^{-1}\|\le\sqrt{2}\, C$. These bounds hold uniformly for
the sequence in \cref{thm:uniform}.
\end{lemma}
\begin{proof}
Use the differential $d=\left(\begin{smallmatrix}b&S\\0&b^*\end{smallmatrix}\right)$.
If $da+ad=1$, represent the coefficient algebra faithfully on a Hilbert
space and apply the identities there. For every vector $\xi$,
\[
 \|\xi\|^2\le \|a\|\|\xi\|(\|d^*\xi\|+\|d\xi\|)
       \le \sqrt{2}\,\|a\|\|\xi\|\,\|(d+d^*)\xi\|.
\]
Orthogonality of $d\xi$ and $d^*\xi$ follows from $d^2=0$. The self-adjoint operator $d+d^*$ is
bounded below, hence invertible. Its restrictions to the diagonal and
anti-diagonal copies are $B+S$ and $B-S$. Spectral permanence returns
the bound to the coefficient algebra. Finally multiplication in degree
$p$ by $\ip^{p(p-1)+s}$ identifies the source of $S$ with the signed
reversed dual used for $T$. This is a diagonal unitary change in the
mapping cone and preserves the contraction estimate.
\end{proof}

\subsection{Connecting consecutive levels}
Our goal is a path from $\diag(U_j,1)$ to $\diag(1,U_{j+1})$.
After left multiplication by $\diag(U_j^{-1},1)$ the problem reduces
to contracting $\diag(U_j^{-1},U_{j+1})$ to the identity with uniform
estimates. The infinite multiplicity of each label lets us embed the
$K_{j,\ev}$ in mutually orthogonal subspaces, using the same copy of
each level on both adjacent time intervals.

The rotation below follows \cite[\S4]{HR1} and \cite[\S5]{HX}. For
subdivision paths on
closed PL manifolds see also \cite[Appendix B.1]{WXY}. Write $J=J_j$, $S=S_j$,
$S'=S_{j+1}$ and $\mathcal B=B_j\oplus B_{j+1}$. On two consecutive
levels start with $D_0=(-S)\oplus S'$ and linearly replace $S'$ by
$JSJ^*$. Next take
\begin{equation}\label{eq:rotate}
 D_\theta=\begin{pmatrix}
 -\cos\theta\, S&\sin\theta\, SJ^*\\
 \sin\theta\, JS&\cos\theta\, JSJ^*
 \end{pmatrix},\qquad 0\le\theta\le\pi/2 .
\end{equation}
The first path consists of chain maps homotopic to the initial duality
after the phase change. In the second path $D_\theta$ is the congruence
by $\diag(1,J)$ of a scalar orthogonal two-by-two matrix tensored with
$S$. The scalar matrix has rows $(-\cos\theta,\sin\theta)$ and
$(\sin\theta,\cos\theta)$. The adjoint of $J$ is a chain equivalence for
the reversed adjoint differentials. These facts give homotopy equivalences
on the two paths, even when $J$ is rectangular.

At every parameter use the quotient
$(\mathcal B+D)(\mathcal B-D)^{-1}$ on even degrees.
The direct sums over $j$ of the maps and of the inverse data are bounded
by \cref{thm:uniform}. On the first path this follows by adding the
given homotopy multiplied by the path parameter. On the second it
follows by composing the three equivalences. The cone argument of
\cref{lem:gap} thus gives invertibility on the direct sum at every
parameter. Norm continuity and compact parameter intervals give one
inverse bound for all $j$ and all parameters.

Let $D_*$ be the last, off-diagonal matrix. Keep the denominator fixed
and use
\[
 (\mathcal B+V_t D_* V_t^*)(\mathcal B-D_*)^{-1},\qquad
 V_t=\diag(e^{\ip t},1),\quad 0\le t\le\pi .
\]
The numerator is unitarily conjugate to $\mathcal B+D_*$, and at the
endpoint the quotient is the identity. Altogether this connects
$\diag(U_j^{-1},U_{j+1})$ to $1$. Multiply on the left by
$\diag(U_j,1)$ and reverse the path. The resulting path connects
$\diag(U_j,1)$ to $\diag(1,U_{j+1})$.

\begin{prop}[The localization path]\label[proposition]{prop:path}
Concatenation on the intervals $[j,j+1]$ gives an invertible $U$ in
the unitization of $\CL(X)$ with $U-1\in\CL(X)$.
\end{prop}
\begin{proof}
Giving the three stages equal time on each interval, we obtain a
common modulus of continuity for the paths and their inverses from
the resolvent identity and the uniform bounds. Only two finite
levels are active at any time.

To see that propagation can be controlled, observe that for all
self-adjoint factors to be inverted,
including the conjugated numerator on the last stage, the spectra
lie in $[-C,-c]\cup[c,C]$ with $0<c<C$ independent of the level
and parameter. Approximate $x^{-1}$ there by one real odd polynomial
$\varphi$. Replacing an approximant $\varphi_0$ by
$(\varphi_0(x)-\varphi_0(-x))/2$ does not increase the error. Each such factor
interchanges parity, as does its odd polynomial. Thus each approximated
quotient preserves even degrees. For each
$\eps>0$ both paths have continuous approximants on each interval
with error $\le\eps$ and propagation at most $C_\eps h_j$ there.
Take the approximants on the active blocks, using the identity outside.
At neighboring ends replace both endpoint values by their average,
adding the affine interpolation of the endpoint errors on each
interval. These corrections have norm at most $\eps$, propagation
$O_\eps(h_j)$, and a common Lipschitz bound. The corrected paths
are continuous, with uniform error at most $2\eps$. Hence $U-1$ and
$U^{-1}-1$ belong to the closure defining $\CL(X)$.
\end{proof}

Put $\Kc_{\mathcal T,\LK}=[U]$. An exact inverse on the cover need not have finite
propagation at any integer time. The approximation in
\cref{prop:path} avoids making that assumption.

\subsection{Compression with coefficients}
We will use compression twice. A flat bundle recovers the higher
index of a finite complex. More general coefficients will allow us to
test equality of classes on the base itself in \cref{lem:late}.

Fix the odd localization isomorphism $\ell_-$ of
\cite[Proposition 4.2 and Theorem 4.4]{DWW} using the Paschke
projection $(1+F)/2$ modulo compacts and the boundary exponential
$\exp(-2\pi\ip e)$ on a self-adjoint lift. We use this same
exponential in $KK_1(\C,D)\cong K_1(D)$ for every coefficient algebra
below. For a regular self-adjoint operator $D_0$ with compact resolvent this
choice gives $(D_0+\ip)(D_0-\ip)^{-1}$, as in \cref{lem:cay}. We write $\Kc$
also for the class corresponding to the localization representative.
The ample representation $\pi$ of $C(X)$ is absorbing by
\cite[Theorem 2.2]{DWW}.

For compact $X$, the asymptotic commutation condition of \cite{DWW}
gives the same algebra of compact paths as our propagation model.
Indeed, for every fixed partition $\sum_k\chi_k^2=1$,
\[
 \sum_k\chi_k T(t)\chi_k-T(t)=\sum_k\chi_k[T(t),\chi_k]\longrightarrow0.
\]
Given $\eps>0$, choose partitions of mesh tending to zero.
Start the $k$th compression far enough out for its error to be at
most $2^{-k}\eps$ thereafter, retaining the original path initially
and interpolating over unit intervals between successive choices. The compression maps are contractive,
so uniform continuity is preserved. Conversely small propagation implies
asymptotic commutation, first for a fixed real function by grouping
its values into narrow adjacent intervals, then by taking real and
imaginary parts.

\begin{lemma}[Compression on a late slice]\label[lemma]{lem:compression}
Let $D$ be a separable unital $C^*$-algebra and
$p\in M_m(C(X)\otimes D)$ a projection. Denote its representation
on the amplified Hilbert $D$-module by $P$. If $U$ is an invertible
with scalar part one representing $\ell_-(x)$ for
$x\in KK_1(C(X),\C)$, then for all sufficiently large $t$ the
following operator is invertible and represents
$[p]\otimes_{C(X)\otimes D}(x\boxtimes1_D)$ in $K_1(D)$.
\begin{equation}\label{eq:compress}
 C_P(U(t)\otimes1_D),\qquad C_P(Z)=1-P+PZP .
\end{equation}
Matrix amplifications of either factor are understood.
\end{lemma}
\begin{proof}
\proofpart{Independence of the representative}
Write $Z=U(t)\otimes1_D$. Approximation of $p$ by finite tensor sums
gives $\|[P,Z]\|\to0$. The errors in the two inverse identities for
$C_P(Z),C_P(Z^{-1})$ are
\[
 -PZ(1-P)Z^{-1}P,\qquad -PZ^{-1}(1-P)ZP .
\]
Each has norm at most $\|[P,Z]\|\|Z^{-1}\|$. Thus the compression
is invertible on a tail and is the identity modulo the compact
operators with coefficients. Continuity makes its class constant
there. This eventual class depends only on $[U]$.
For a stabilized homotopy first divide out its scalar matrix on the
right. The inverse bounds and convergence of the commutators are
uniform on the compact parameter interval, the latter by a finite
norm net. Identity summands contribute zero.

\proofpart{Identifying the Kasparov product}
By additivity and the Paschke description in \cite[Theorem 4.4]{DWW},
it suffices to work with projection generators, allowing matrices
and formal differences. For a $k$ by $k$ lift we amplify $P$ to
$P\otimes1_k$.

Write $D(\pi)$ for the pseudolocal operators,
those $T$ for which $[T,\pi(a)]$ is compact for every $a\in C(X)$.
The Paschke quotient is $D(\pi)/\mathcal K$. Here $D_T(\pi)$ and
$C_T(\pi)$ denote the algebras of bounded uniformly continuous paths
into $D(\pi)$ and the compact operators $\mathcal K$, respectively
(without asymptotic commutation), while $D_L(\pi)\subset D_T(\pi)$
and $C_L(\pi)=D_L(\pi)\cap C_T(\pi)$ impose asymptotic commutation
with $\pi(C(X))$. Write $e=(1+F)/2$ for a self-adjoint lift of
such a projection. By \cite[Proposition 4.2]{DWW} choose a bounded
self-adjoint lift $e_t$ in $D_L(\pi)$ with $e_t-e\in C_T(\pi)$
as a path. Thus the difference is compact at each $t$,
$e_t^2-e_t\in C_L(\pi)$ as a path, and the localization representative
is $\exp(-2\pi\ip e_t)$. Put $E_t=e_t\otimes1$.
Deleting the two off-diagonal corners relative to $P$ changes $E_t$
by norm $\|(1-2P)[E_t,P]\|=\|[P,E_t]\|\to0$. The integral formula for
the difference of unitary exponentials, compressed to the $P$-corner
(the $(1-P)$-corners agree identically), gives
\[
 \|\exp(-2\pi\ip PE_tP)-C_P(\exp(-2\pi\ip E_t))\|
 \le 2\pi\|[P,E_t]\| .
\]
For large $t$ the right side is less than one, so the straight
segment to the unitary stays invertible. Now hold $t$ fixed and
interpolate linearly from $PE_tP$ to $P(e\otimes1)P$. In the
quotient by the compact operators with coefficients this is a
constant projection, since $e_t-e$ is compact and $[e\otimes1,P]$
is compact by pseudolocality. Exponentiation therefore gives a
homotopy in one plus the compact ideal.

On the range of $P$ the endpoint lift corresponds to $P(F\otimes1)P$,
and on the complement to the degenerate operator $-1$. For clarity,
let $T_\xi$ denote column multiplication by
$\xi\in p(C(X)\otimes D)^m$ in the represented modules. Then
\[
 P(F\otimes1)^{(m)}P T_\xi-T_\xi(F\otimes1)
 =P\big((F\otimes1)^{(m)}T_\xi-T_\xi(F\otimes1)\big)
\]
is compact by finite tensor approximation. The adjoint condition
follows by taking adjoints, and the positivity condition is automatic
because the projection cycle has operator zero. The Kasparov
connection criterion identifies the endpoint with the claimed
product, with the same exponential sign.
\end{proof}

\subsection{The flat bundle and the finite index}
Write $\mathcal V_f$ for the flat right $A$-line bundle of $f$, with
transport convention given by the lifted right-module bases. For
$x\in K_1(X)$ set
\[
 \mu_f(x)=[\mathcal V_f]\otimes_{C(X)\otimes A}(x\boxtimes1_A).
\]

\begin{prop}[Compression and the Mishchenko index]\label[proposition]{prop:asm}
For the above localization cycle,
\begin{equation}\label{eq:asm}
 \mu_f(\Kc_{\mathcal T,\LK})=\Sign_\Ga(X,\LK,f).
\end{equation}
\end{prop}
\begin{proof}
By \cref{lem:compression} with $D=A$, the index is represented
on each sufficiently late integer slice by compression to an
isometric copy of $\mathcal V_f$. To compare this compression with
the twisted matrices, we first work in local flat frames.
A finite family of flat trivializations and a partition of squares
give an inclusion into $X\times A^m$ with fiber isometries $v_x$.
Write $P$ for the projection onto this subbundle. It acts separately
on each basis coordinate with its full coefficient space, so at time
$j$ it preserves the active block. The compression \eqref{eq:compress}
is the identity off this block and on the kernel of $P$ within it.
On the range in this block its matrix in lifted fiber
coordinates is $V_j^*(U_j\otimes 1)V_j$, where $V_j$ is the direct
sum of $v_x$ with one summand per basis vector.
If $x,y$ are sufficiently close in one small carrier and
$\theta_{xy}$ is flat transport from $y$ to $x$ inside that carrier,
then
\[
 \|v_x^*v_y-\theta_{xy}\|\le \omega(d(x,y)),\qquad
 \omega(\delta)\longrightarrow0.
\]
Indeed on a smaller chart use parallel unit frames and uniform continuity
of the inclusion. A finite shrinking of the cover gives a uniform modulus.

The direction of transport matters for noncommuting coefficients.
In a single sheet over a carrier write the compatible lifts of the
input at $y$ and output at $x$ as $e_y g_y$ and $e_x g_x$ relative
to the chosen bases. The entry $c$ becomes $c\,g_xg_y^{-1}$, since
we must translate the input back to $e_y$. For duality the same order
follows from $e_xg_x\overline{\phi(e_yg_y)}$ in \eqref{eq:eval}.
Adjoints reverse transport.

Approximate both the ordinary and the twisted quotients by
$(1+2S_j\varphi(B_j-S_j))|_{\ev}$, with one odd polynomial on the
joint spectral bounds of \cref{lem:gap}. For fixed degree $k$ every
word uses carriers in a ball of radius $C(k+1)h_j$. For large $j$ this
ball lies in a single flat chart. Intermediate transport factors cancel.
Thus each scalar entry acquires the factor $\theta_{xy}$ in the
lifted word and $v_x^*v_y$ in the compression. The number and norms
of entries per row and column are bounded for fixed $\varphi$ by
\cref{lem:mesh,thm:uniform}. The norm difference therefore tends to
zero. Letting the polynomial error tend to zero gives
\[
 \|V_j^*(U_j\otimes1)V_j-U_j^A\|\longrightarrow0
\]
for the twisted quotient $U_j^A$. Its inverses are uniformly bounded,
so the straight segment preserves invertibility for large $j$.
By \cref{prop:sd} the rotation \eqref{eq:rotate} over $A$ connects
$\diag((U_j^A)^{-1},U_{j+1}^A)$ to the identity after the final phase.
Consequently every level has the initial finite signature, proving
\eqref{eq:asm}.
\end{proof}

\section{Independence and collapse in \texorpdfstring{$K$}{K}-homology}\label{sec:collapse}

\subsection{Detecting equality on a sequence of slices}
Proposition~\ref{prop:path} joins successive levels of a single
subdivision tower. When comparing two towers, however, a common
refinement gives a homotopy at each level with no evident way of
making these homotopies compatible as the level varies.

The key observation is that we can fix the coefficient class before
choosing the level at which to compare the two representatives. For
a finite polyhedron $Y$, a single Spanier--Whitehead $K$-duality
coevaluation class suffices. Represented by a difference of projections,
it detects the entire group $K_1(Y)$, including the torsion that
ordinary integer pairings may miss. For a related finite-scale
approach see \cite[\S6]{Toyota}.

Small commutators alone would give too little control. For
$P=\diag(1,0)$ and $Z_j=2^{-j}\left(\begin{smallmatrix}0&-1\\1&0\end{smallmatrix}\right)$
we have $\|[P,Z_j]\|=2^{-j}$, yet $PZ_jP=0$ on the range of $P$.
Here $\|Z_j^{-1}\|=2^j$. The uniform inverse bound below rules out
this failure of compression.

\statementroom{13}
\begin{lemma}[Comparison on late slices]\label[lemma]{lem:late}
Let $Y$ be a compact finite polyhedron and $U,V$ invertibles with
scalar part $1$ in the unitized localization algebra on a common
very ample module $(\HH,\pi)$. Suppose that for $t_j\to\infty$ there
are separable modules $(\HH_j,\pi_j)$, intertwining isometries
$i_j,k_j:\HH\to\HH_j$ and norm-continuous paths of invertibles
$W_j(s)\in 1+\mathcal K(\HH_j)$ with endpoints
\[
 W_j(0)=1+i_j(U(t_j)-1)i_j^*,\qquad
 W_j(1)=1+k_j(V(t_j)-1)k_j^* .
\]
Assume uniform bounds on the norms of $W_j(s)$ and their inverses
over all $j$ and $s\in[0,1]$, and suppose that for each $a\in C(Y)$
\begin{equation}\label{eq:comm-test}
 \sup_{0\le s\le1}\|[\pi_j(a),W_j(s)]\|\longrightarrow0 .
\end{equation}
Then $[U]=[V]$.
\end{lemma}
\begin{proof}
Put $A_Y=C(Y)$. This separable commutative algebra satisfies the
UCT and has finitely generated $K$-groups since $Y$ is a finite
polyhedron. Choose an even commutative Spanier--Whitehead $K$-dual
$\mathcal E$ and a coevaluation $e\in K_0(A_Y\otimes \mathcal E)$
\cite[Theorems 2.2, 3.1 and 6.2]{KS}. Concretely, take a finite
$2N$-dual $W$ of $Y_+$ in sufficiently high even degree. Use
$\mathcal E=C_0(W\setminus\{w_0\})$ at its basepoint $w_0$ and
pull the Bott class back along $Y_+\wedge W\to S^{2N}$ to obtain $e$.
The triangle identities give
an isomorphism
\[
 KK_1(A_Y,\C)\longrightarrow K_1(\mathcal E),\qquad
 x\longmapsto e\otimes_{A_Y\otimes \mathcal E}(x\boxtimes1_{\mathcal E}).
\]
For the inclusion $\iota:\mathcal E\to\mathcal E^+$ into the
forced unitization, split exactness makes $\iota_*$ injective on
$K_1$. Naturality of the Kasparov product gives
\[
 \iota_*\big(e\otimes_{A_Y\otimes\mathcal E}(x\boxtimes1_{\mathcal E})\big)
 = (\id_{A_Y}\otimes\iota)_*e\otimes_{A_Y\otimes\mathcal E^+}
       (x\boxtimes1_{\mathcal E^+}).
\]
Write $(\id_{A_Y}\otimes\iota)_*e=[p]-[q]$ for matrix projections
over $A_Y\otimes\mathcal E^+$.
It suffices to compare the two compressed classes of
\eqref{eq:compress} for each of these projections. This step uses the
whole coefficient class, even when all scalar index pairings vanish.

Fix one projection $p\in M_m(A_Y\otimes \mathcal E^+)$, using the spatial tensor
product. Denote its
unstabilized amplification by $P=(\pi\otimes 1_{\mathcal E^+})^{(m)}(p)$ and
its level-$j$ stabilized amplification by
$P_j=(\pi_j\otimes 1_{\mathcal E^+})^{(m)}(p)$. Each of the two amplified
isometries identifies $P$ with the restriction of $P_j$ to its
range, which reduces $P_j$. Write
$Z_{j,s}=W_j(s)\otimes 1$ with matrix identities understood.
We claim that
\[
 \sup_s\|[P_j,Z_{j,s}]\|\longrightarrow0 .
\]
Indeed this follows from \eqref{eq:comm-test} on finite tensor sums.
Approximating the fixed element $p$ in $M_m(A_Y\otimes \mathcal E^+)$ by such
a sum $p_0$ gives $\|P_j-P_{j,0}\|\le\|p-p_0\|$ uniformly in $j$ by
contractivity of $*$-homomorphisms, costing at most
$2\sup_{j,s}\|W_j(s)\|\,\|p-p_0\|$ in this commutator.

The two inverse errors in the proof of \cref{lem:compression}
are both bounded by
\[
 \sup_s\|[P_j,Z_{j,s}]\|\;\sup_s\|Z_{j,s}^{-1}\|.
\]
The uniform inverse bound makes this product less than one for every
sufficiently large $j$. The entire compressed path then consists of
invertibles equal to one modulo the compact operators with coefficients.
At the endpoints split off the ranges of the amplifications of $i_j$ and $k_j$,
respectively. The compressions become
\[
 C_P(U(t_j)\otimes1)\oplus1 \quad\text{and}\quad
 C_P(V(t_j)\otimes1)\oplus1 .
\]
The two complements can differ. Each corner inclusion gives the
usual Morita identification with $K_1(\mathcal E^+)$, so the path
equates the two eventual classes in \eqref{eq:compress}.
Subtracting the results for $p$ and $q$ gives equality under the
injective test above. At no point do we need to relate $W_j$ to
$W_{j+1}$.
\end{proof}

A useful sufficient condition for \eqref{eq:comm-test} is uniform
approximation, to each tolerance $\eta>0$, by operators of propagation
tending to zero uniformly in $s$. Compactness is required of the
actual differences $W_j(s)-1$. For the commutator estimate the
approximants need only be bounded.

For a real continuous function $a$, split its range into half-open
intervals of length $\delta$ and replace $a$ by the corresponding
step function. At sufficiently small propagation an approximant $T$
has only the main and the two adjacent block diagonals, by uniform
continuity of $a$. Each adjacent diagonal has norm at most $\|T\|$,
since its input and output blocks are separately orthogonal. The step
commutator has norm at most $2\delta\|T\|$, and undoing the replacement
costs at most as much again. The error from approximating $W_j(s)$
is at most $2\|a\|\eta$. First choose $\delta,\eta$, then $j$.
Use the spectral projections of the represented real function for
these blocks. The same bound applies to rectangular operators by
placing them in an off-diagonal corner of the direct sum of the two
representations. Real and imaginary parts suffice for complex functions.

\begin{cor}[Perturbations on shrinking blocks]\label[corollary]{cor:small}
Let $U,V$ be as in \cref{lem:late}. Suppose that for every $\eta>0$
and all sufficiently large $j$, $U(t_j)V(t_j)^{-1}$ is within $\eta$
of a block diagonal operator equal to the identity off finitely many
orthogonal finite blocks spanned by labelled atoms. Suppose the
maximum diameter of their label sets tends to zero for fixed
$\eta$. Then $[U]=[V]$.
\end{cor}
\begin{proof}
Choose $\eta\downarrow0$ and a subsequence along which both the errors
and diameters tend to zero. The quotients have uniformly bounded
inverses. Hence so do the straight segments to the approximants
after discarding finitely many terms. On each block deform the
approximant to its polar unitary by interpolating the positive factor
to one. Contract the unitary using a self-adjoint logarithm of norm
at most $\pi$. Both norms and inverse norms stay uniformly bounded.
For each continuous function the commutators on these paths tend
to zero by its oscillation on the blocks, and on the initial segments
by norm proximity. Right multiplication by $V(t_j)$ gives the paths
of \cref{lem:late}.
\end{proof}
\subsection{Changing the triangulation}
The overlay of two regular meshes can contain arbitrarily thin
simplices. This is why \cref{lem:blocks} was formulated in terms
of diameters and the number of simplices in a star. We need to
bound these two quantities on a common refinement at each level.

\begin{prop}[Independence of the subdivision tower]\label[proposition]{prop:ind}
The class $\Kc_{\mathcal T,\LK}$ is independent of the initial compatible
triangulation, the ordered midpoint choices and the local choices specified
in \cref{sec:control}.
\end{prop}
\begin{proof}
\proofpart{1. Bounding the complexity of an overlay}
Compare two towers at equal levels. We first give a uniform bound on
the combinatorial complexity of a common refinement. Fix a common finite linear subdivision of the two initial
triangulations. On each of its simplices the affine structures of both
initial triangulations agree. Both
meshes at level $j$ have diameter bounded by $Ch_j$ in a fixed PL
metric, and every top simplex has volume at least $ch_j^n$ by
bi-Lipschitz equivalence of the two initial metrics. The ball argument
in \cref{lem:mesh} implies that each simplex intersects at most a
bounded number of simplices of the other mesh. Intersect both complexes
inside each of the fixed affine pieces and take the face subdivision
of the resulting polytopes. The intersections agree on faces. A bounded
number of hyperplanes in fixed dimension yields a bounded number of
faces and flags. Thus each old simplex is subdivided into a bounded
number of simplices. One more barycentric subdivision puts the new
vertex stars strictly inside both old stars. Order the barycenters
by face dimension, placing the singular vertices first among the
vertices of dimension zero. The resulting complex is a linear
subdivision in each old simplex of either mesh, since all cuts and
triangulations were made inside common affine pieces. A new closed
star is covered by the subdivisions of the old simplices meeting
one old carrier. There are boundedly many by \cref{lem:mesh}, and
each has boundedly many new faces. Thus the core has bounded stars
and mesh $O(h_j)$, as required by \cref{lem:blocks}. No shape
estimate on the intersection simplices is used.

\proofpart{2. Transporting the marked data}
The link of the common star subdivides the old link by the radial
construction in \cref{lem:star}. Its size is uniformly bounded. In the
transported old bases the homology markings are carried by subdivision
matrices with uniformly bounded integer entries and sizes. Only
finitely many marked local models result. The markings and induced link orientations agree by
the end identification. Choose one basis and one primitive for each
common model. For the refined duality cone use the filtration
of \cref{thm:uniform}. Its local pieces have the finite models just
described, and its quotient uses the cap assertion of \cref{lem:blocks}.
For each subdivision cone the old subdivided stars including the
collars have bounded complexity. The quotient uses the relative
subdivision assertion of that lemma. In both filtrations the
off-diagonal incidence and the comparison homotopies have bounded
local matrices and carrier diameters $O(h_j)$. Thus \cref{lem:filter}
gives the required bounds in both comparisons.
The rotations of \cref{sec:loc} therefore give two controlled paths
at each $j$ to the same intermediate representative. Their concatenation,
with the second reversed, meets \cref{lem:late}. Changes on the same
mesh are included by the identical argument using the identity map and
the local diagonal homotopies. All modules can be placed in the same
amplification with label-preserving inclusions.

\end{proof}

\begin{remark}[Changes supported near the tips]\label[remark]{rem:variable}
The data on shrinking marked stars may also vary beyond a
finite list, provided each construction satisfies the bounds of
\cref{thm:uniform} and its integer slices agree with a fixed model on
the same tower off the marked stars and their incident simplices.
Here agreement means that after identifying common coordinates
isometrically with labels and degrees preserved, and adjoining the
remaining coordinates separately, both
indices of each changed entry of $b$ or $S$ lie within $Ch_j$ of
the same marked point. In this extension the uniform bounds are assumed.

To see this, compare each tower to its fixed model.
Use orthogonal level summands of the common amplification with the
identifications above. Extend $b,S$ by zero on unused coordinates and the invertibles $U_{ij}$
by the identity. For any fixed tolerance use a single odd polynomial
$\varphi$ approximating the reciprocal on the common spectral bounds away
from zero furnished by \cref{prop:path}. Then
\[
 A_{ij}=1+2S_{ij}\varphi(B_{ij}-S_{ij})|_{\ev},\qquad
 D_{2j}=1-2S_{2j}\varphi(B_{2j}+S_{2j})|_{\ev}
\]
approximate $U_{ij}$ and $U_{2j}^{-1}$ respectively, exactly on unused
coordinates. Hence $1+(A_{1j}-A_{2j})D_{2j}$ approximates
$U_{1j}U_{2j}^{-1}$ uniformly to arbitrary accuracy. Telescoping each
difference of words produces terms containing at least one changed
entry. As the remaining factors have propagation $O(h_j)$ for fixed
$\varphi$, both endpoints lie in a ball of radius $C_\varphi h_j$
about the same marked point. These balls are eventually disjoint,
so \cref{cor:small} applies. The argument also covers any
interpolations with the same integer slices that define invertibles
in the unitized localization algebra.
\end{remark}

\subsection{Comparing two fillings}
Having made the class independent of the triangulation, we can
choose identical subdivisions on a common piece of two spaces.
After collapsing the exteriors, every discrepancy in a matrix word
of fixed length is visible only near the collapsed point.

\begin{lemma}[Agreement on a common core after collapse]\label[lemma]{lem:ext}
Suppose two spaces as above, possibly closed manifolds, contain
the same compact oriented codimension-zero PL submanifold $M$ in
their regular parts. Assume both inclusions preserve orientation.
Triangulate both spaces with $M$ and $\dd M$ subcomplexes and use
the same triangulation and order on $M$. Push each class to $Y=M/\dd M$ (take $Y=M_+$ if
$\dd M=\varnothing$) by collapsing the complement of $\Int M$ to one point. Their images agree.
\end{lemma}
\begin{proof}
\proofpart{Identifying the push-forward}
The space $Y$ is a finite polyhedron. For nonempty $\dd M$,
collapsing the outer edge of a closed PL collar of $\dd M$ in $M$
replaces the collar by a cone on $\dd M$ with one shared apex $o$,
while for $\dd M=\varnothing$ we have $Y=M_+$.
For each collapse $c$ choose the target label set to contain the
images of all source labels. Relabel the atomic coordinates by $c$
and embed them isometrically into the target amplification. Each
target label occurs with infinite multiplicity, even when countably
many source labels map to it.
Uniform continuity preserves the vanishing propagation condition.
For each projection over $C(Y)$ with coefficients, the compression
of the relabelled path is the compression for the pulled-back
projection, extended by the identity. By \eqref{eq:compress} and
associativity these pairings agree with those of $c_*$ of the source
class. The injective coefficient test in the proof of \cref{lem:late}
therefore identifies the relabelled class with this push-forward.
Identify the common simplex coordinates of the two copies
of $M$ and give each exterior its own further coordinates labelled by
the collapsed point $o$. Use mutually orthogonal level summands
and take the direct sum of these embeddings once for the whole path.
Extend $b,S$ by zero and invertibles by the identity on unused coordinates.

\proofpart{Cancellation in the interior}
At time $j$ denote the two invertibles by $U_{1j},U_{2j}$. We show that
$W_j=U_{1j}U_{2j}^{-1}$ is, to any fixed accuracy, an identity plus a
matrix in a shrinking neighborhood of $o$. Use the same polynomial
$\varphi$ to approximate both inverses of $B-S$ and put
\[
 A_{ij}=1+2 S_{ij}\varphi(B_{ij}-S_{ij})\big|_{\ev}.
\]
Choose $\varphi$ odd as in \cref{prop:path}, so $S_{ij}\varphi(B_{ij}-S_{ij})$
preserves parity. Similarly
approximate $U_{2j}^{-1}$ by $D_{2j}$ using $-S_{2j}$. The expression
\begin{equation}\label{eq:diffU}
 1+(A_{1j}-A_{2j})D_{2j}
\end{equation}
approximates $W_j$ uniformly, since
$W_j-1=(U_{1j}-U_{2j})U_{2j}^{-1}$. Taking the difference first is
important. The product $A_{2j}D_{2j}$ alone need not equal $1$ even
deep in the common interior.

Fix the accuracy and hence the degree of $\varphi$. By compactness
and \cref{lem:mesh}, all marked stars eventually miss $M$, so the cone
primitives contribute no entries there. A word in the boundary and
cap matrices is computed identically on both sides until it meets
the seam. If $\dd M$ is empty, the difference vanishes on $M$ and all
exterior labels are $o$. Otherwise each interior row or column of
$A_{1j}-A_{2j}$ farther than $C_\varphi h_j$ from $\dd M$ vanishes,
since its whole word stays inside $M$. Right multiplication by $D_{2j}$
leaves this row bound unchanged and enlarges the column collar by at
most $C_\varphi h_j$, increasing the constant if needed. Thus both
indices of every nonzero entry of the perturbation in \eqref{eq:diffU}
are labelled in a neighborhood of $o$ of diameter tending to zero.
The extra exterior coordinates are labelled at $o$ itself.

The active coordinates in this neighborhood form one finite block,
so \cref{cor:small} applies.
\end{proof}

\begin{proof}[Proof of \cref{main:B}]
The uniform estimates and the localization path come from
\cref{thm:uniform,prop:path}. To identify the resulting class, we
first arrange matching triangulations on the core of $X$ and the
first half of $DM$. By \cref{prop:ind} we are free to make this choice.

One preliminary barycentric subdivision makes $\dd M$ full in $M$,
since any flag of boundary faces lies in $\dd M$. Gluing two copies
then gives a simplicial double. In particular no interior simplex
spanned entirely by boundary vertices gets duplicated. On $X$ we
cone the subdivided boundary directly. A single order on $M$ extends
to both spaces, with the cone vertices first on $X$, so the induced
midpoint orders continue to agree on $M$ at every level.

The common-core comparison of \cref{lem:ext} now gives
\eqref{eq:collmain}.
Since $Z=X\sm\Int M$ is a disjoint union of closed cones, $K_1(Z)=0$,
and \eqref{eq:obstructionseq} makes $q_*$ injective. The right side
of \eqref{eq:collmain} is independent of the marking, hence so is
the class on $X$. We henceforth denote it by $\Kc(X)$.
\end{proof}

\medskip\noindent\emph{Cutting after collapse.}
We can now see \eqref{eq:cut} at the level of classes. Glue the two
capped sides along their common caps. The prescribed extensions agree
there, so the maps define one map on the union. Contract its restriction
on every cap to the same value in $B\Ga$ and extend this homotopy
over the union by the homotopy extension property. If $F\ne\varnothing$,
the resulting map on $P$ factors through
\[
 P/F=(M_1/\dd M_1)\vee(M_2/\dd M_2).
\]
By \cref{lem:ext}, the two components of the pushed-forward class
in this wedge are precisely the collapses of $\Kc(X_1)$ and $\Kc(X_2)$.
Additivity of reduced $K$-homology and \cref{prop:asm} give the formula.
For $F=\varnothing$ use disjoint union. Using common cap maps makes the
two factorizations compatible. The proof in \cref{sec:cut} supplies
the finite null-bordism without any appeal to localization.

\subsection{The obstruction at one end}\label{sec:criterion}
We now drop all assumptions about markings. To read one coordinate
of $\delta$, start with the indicator of a single cone. Its exponential
boundary winds once on a collar. By \cref{lem:ext} we can move this
calculation to $S^1\times F_a$, where \eqref{eq:asm} reduces it to a
finite matrix. Both ambient spaces in this comparison are closed
manifolds.

\begin{proof}[Proof of \cref{main:A}]
If $\dd M$ is empty the assertion follows from the basepoint
splitting. Otherwise \eqref{eq:obstructionseq} identifies the
obstruction group with a subgroup of $\bigoplus_a\Z$. We compute
the coordinate at $F_a$ by winding once across an inner collar.

\medskip\noindent\emph{From the boundary map to a circle.}
Extend the indicator of the $a$th cone in $Z$ to a real function
$h_a$ on $X$ by letting it increase from zero to one in the outward
direction across the collar and setting it equal to zero elsewhere
off that cone. Since $\exp(2\pi\ip h_a)$ equals one on $Z$, it
descends to a unitary $u_a:Y\to S^1$. For $x\in K_1(Y)$,
\[
                   \delta(x)_a=\pm\langle[u_a],x\rangle .
\]
Indeed the exponential boundary in $K$-theory sends the indicator
to $[u_a]$ up to convention. Pairing the indicator with $\delta(x)$
and pairing its boundary with $x$ use the same extension element
for $C_0(O)\to C(X)\to C(Z)$, by associativity of the Kasparov
product. The sign is common to all components.

On $DM$ the function $u_a r$ is one off the collar. Embed the same
closed collar into $S^1\times F_a$, taking the positive circle
direction to be outward. Both embeddings preserve orientation.
Triangulate the collar identically on the two sides, extend the
triangulations and orders, and collapse the complement of the open collar.
The winding function factors through the resulting common quotient.
On the product it has degree one in the circle variable and is constant
on each fiber. Thus \cref{lem:ext} gives
\[
 (u_a)_*\eta_M=p_*\Kc(S^1\times F_a),\qquad
 p:S^1\times F_a\longrightarrow S^1 .
\]

\medskip\noindent\emph{Computing the multiplicity.}
The Mishchenko pairing for the circle identifies $K_1(S^1)$
with $K_1(C_r^*\Z)$ up to the choice of generators. Indeed the
Poincar\'e line on the two circles has class $1\pm u\widehat u$
for their respective odd generators, so the coefficient of
$\widehat u$ is the ordinary pairing with $u$ up to a fixed sign.
By \cref{prop:asm} we may therefore compute the winding of the
finite signature for $p$.

Use a lifted edge $e$ from $x$ to $xz$, with $be=x(z-1)$ and
diagonal $x\otimes e+e\otimes xz$. Here $z$ is the coordinate
unitary under $C_r^*\Z=C(S^1)$. On the link split the rational
chains into homology and contractible boundary pairs, and transfer
the diagonal to homology. The product cell calculation gives the
simplicial signature. Indeed subdivision of the product cells is a
chain equivalence by the relative cell filtration of \cref{lem:blocks},
and the two diagonals are homotopic by induction on the faces of each
contractible lifted product cell as in \cref{prop:sd}. The splitting
on the link then extends over $\Q\Z$.

In the resulting complex $B=b+b^*$ preserves link degree, whereas
$S$ pairs degrees $k$ and $2s-k$. On a nonmiddle pair, multiplication
by $-1$ on just one summand fixes $B$ by conjugation and negates
$S$. This sends the quotient in \eqref{eq:signature} to its inverse,
so the block contributes zero in the torsion-free group
$K_1(C(S^1))$. When $s$ is odd a symplectic basis gives the same
argument on the middle space, changing sign on one Lagrangian
summand.

When $s$ is even, the middle diagonal tensor is the inverse
intersection matrix in dual bases and has the same inertia as the
intersection form. Diagonalize it in real orthogonal coordinates.
The odd input on this block has degree $s+1$, so its phase is
$\ip^{s(s+2)}=1$. Moving the edge past the middle factor contributes
$(-1)^s=1$. The two terms of the symmetrized edge diagonal give
$(1+z)/2$ from odd to even. Hence a nonzero eigenvalue $\lambda$
contributes
\begin{equation}\label{eq:endwind}
 \wind\frac{(z-1)+\lambda(1+z)/2}{(z-1)-\lambda(1+z)/2}
 =\operatorname{sgn}(\lambda).
\end{equation}
To verify this, deform $\lambda$ to its sign. The ratio
$(z-1)/(z+1)$ is imaginary on the circle away from $-1$, and the
displayed quotient is one at $-1$. Thus no zero or pole crosses the
circle. At $\lambda=1$ the quotient is $(3z-1)/(z-3)$, with one
zero inside and its pole outside. At $\lambda=-1$ it is the reciprocal.
In particular a positive middle direction contributes one unit
in absolute value. Reversing the connecting-map convention changes
only the common sign. Summing
over the middle directions gives
$\delta(\eta_M)_a=\varepsilon\operatorname{sign}(F_a)$.

\medskip\noindent\emph{From signatures to markings.}
For odd $s$ the alternating middle form admits a rational symplectic
basis. For even $s$ the intersection lattice on integral homology
modulo torsion is unimodular by Poincar\'e duality. If the signature
is zero and the rank is positive, the lattice is indefinite.
The classification of indefinite unimodular forms
\cite[Chapter V]{Serre} gives $I_{m,m}$ in the odd case and a sum of
hyperbolic planes in the even case. Each admits a rational Lagrangian.
Rank zero is immediate, and conversely a real Lagrangian forces the
signature to vanish. This proves the equivalence.
\end{proof}

For general rational forms the equivalence fails. The rational form
$\langle1,-2\rangle$ has signature zero and no rational isotropic
line. On the manifold links considered here, rational and real
Lagrangians exist under exactly the same condition. An individual
real Lagrangian need not be defined over $\Q$.

\statementroom{7}
\begin{remark}[Boundary multiplicity]\label[remark]{rem:parity}
The boundary formula in the proof of \cite[Theorem 2]{RW} uses the
dimension of the boundary. For our even-dimensional links its factor
is one. There is a parity discrepancy in version 2 of
\cite[Proposition 4.4, pp.~35--36]{ABP} for Witt spaces. The display
in part (1) assigns the factor two to an odd-dimensional filling,
whereas the proof of part (2) uses one when its boundary is even
dimensional. Equation~\eqref{eq:endwind} determines our coefficient
independently after each boundary component is pushed to a point.
\end{remark}

\begin{cor}[Identifying tips]\label[corollary]{cor:blocks}
Partition the boundary components into blocks $\mathcal P$. Let
$X_{\mathcal P}$ be obtained from $X$ by identifying the tips within
each block. Then $\eta_M$ lifts uniquely to $K_1(X_{\mathcal P})$
if and only if
\[
             \sum_{a\in B}\operatorname{sign}(F_a)=0
                      \quad\text{for every }B\in\mathcal P .
\]
\end{cor}
\begin{proof}
The new complement of $O$ has one contractible bouquet of cones
per block. The quotient sends all point generators in a block to
the same generator of its $K_0$, so the induced map adds coordinates
within each block.
The quotient fixes $O$, so naturality of the boundary map gives
the formula. Vanishing of the odd group of the new complement
gives uniqueness.
\end{proof}

For $M=\mathbb{CP}^2\times[0,1]$ the obstruction has coordinates
$(-1,1)$ up to the common sign. Only after the tips are identified
does the class extend. In the same dimension, replacing
$\mathbb{CP}^2$ by $S^2\times S^2$ gives a hyperbolic middle form
and two separate zero coordinates. For a block with more than one tip
the corollary concerns the abstract lift alone. The chain and operator
constructions in this paper use separate tips with connected links.

\section{Comparison with the odd analytic class}\label{sec:analytic}

A cutoff supported in the open core removes all dependence on the
domains at the tips. This local observation leaves a global problem
on the closed double. To compare the classes there, we will have to
control the de Rham equivalences simultaneously over all levels of
subdivision.

Fix a smooth triangulation of $(M,\dd M)$ inducing the specified
PL structure, with smooth nondegenerate embeddings on closed simplices
up to every face. Subdivide as in the proof of \cref{main:B}.
Reflection in the smooth collar gives a triangulation of $DM$ with
the same simplexwise regularity, since each closed simplex lies on
one side. All subsequent PL comparisons are in this fixed structure.
In this depth-one setting the incomplete iterated edge metric on
$X$ is a conic metric. We take it exactly conic near each tip and of
product type in a collar of $\dd M$.
For the general theory of conic operators see \cite{Lesch}.
More explicitly, take the link metric so that the Hodge Laplacian
on $k$-forms has no eigenvalues in $(0,3/4]$ for $|k-s|\le1$.
Multiplication of the link metric by $\varepsilon^2$ multiplies its
positive Laplace eigenvalues by $\varepsilon^{-2}$, so this can be arranged
on every link. By \cite[Lemma 3.1]{Hodge} the only
possible indicial root of the rescaled de Rham operator in
$[-s-1/2,-s+1/2]$ is then $-s$. Equivalently, after shifting
the exponent by $s$ to use the radial measure $dr$, the only
possible root in $[-1/2,1/2]$ is zero.
Use the same metric on the first half of $DM$ and reflect it smoothly.

We first exhibit one admissible domain. The comparison will apply
to every self-dual choice. For each link take the real harmonic
representatives $W_a$ of
$\Ann(L_a)\subset H^s(F_a;\R)$, extending $L_a$ to $\R$.
This is the dual of $H_a/L_a$. Cap product with $[F_a]$ carries
$W_a$ onto $L_a^{\perp_{I_a}}=L_a$ by \cref{lem:obstruction}.
Thus $W_a=W_a^{\perp_Q}$ for the cup pairing $Q$.
To see the boundary condition explicitly, let $\star_a$ be the
link Hodge star. On real harmonic $s$-forms,
\[
 \langle\beta,\star_a\alpha\rangle_{L^2}
 =(-1)^{s+s^2}\int_{F_a}\alpha\wedge\beta
=\int_{F_a}\alpha\wedge\beta=Q(\alpha,\beta).
\]
The sign from $\star_a^2=(-1)^s$ cancels the sign $(-1)^{s^2}$
from interchanging the forms because $s+s^2$ is even.
Hence $W_a^{\perp_Q}=(\star_a W_a)^{\perp_{L^2}}$,
so self-duality is equivalent to $\star_a W_a=W_a^{\perp_{L^2}}$
in either parity. The orthogonal complements here are taken in the
harmonic space. We complexify these real data for the operator below.
The comparison applies to any self-dual Cheeger data in the domain
theorem of \cite{ALMP,Hodge}.

\subsection{Convention and domains}
Let $B_{\mathcal W}=d_{\mathcal W}+d_{\mathcal W}^*$ be the Cheeger
de Rham operator. With $\star$ the complex-linear Hodge star, set
\begin{equation}\label{eq:analytic}
 S_g|_{\Omega^p}=\ip^{p(p-1)+s}\star,\qquad
 \An_X=\ip B_{\mathcal W} S_g\big|_{\Omega^{\ev}},\qquad
 \Ka(X)=[\An_X]\in KK_1(C(X),\C).
\end{equation}
We use the even-form odd signature convention of
\cite[Definition 5.4]{HR2}. The corresponding index is normalized by
the Cayley quotient $(\An_X+\ip)(\An_X-\ip)^{-1}$, as in the final factorization of
\cite[\S5.2.2]{HR2}. For even forms and the rescaled Cayley path on
closed manifolds compare \cite[\S3.2, Lemma 3.2]{LW}.

The analytic input is self-adjointness, compact resolvent and degree
compatibility for the de Rham domain
\cite[Theorems 1 and 5.6]{Hodge}, and preservation of
that domain by $\star$ for self-dual data
\cite[Proposition 6.1, (6.2)]{Hodge},
\cite[(5.2)]{ALMP}.
Since $p(n-p)$ is even, $\star^2=1$ and the total exponent in the
two phases is $n(n-1)+2s-2p(n-p)$, divisible by four. Thus $S_g$ is
a unitary involution, and $B_{\mathcal W}S_g=-S_gB_{\mathcal W}$
on the domain. The last identity follows from the formal identities
on the regular part, interpreted distributionally on the preserved
domain. The product $\ip B_{\mathcal W}S_g$ is self-adjoint there and
its square is $B_{\mathcal W}^2$. It preserves parity. Functions smooth
on the regular part and constant near each tip preserve the domain and
have bounded commutators. For the latter assertion use the first-order
Leibniz rule, with derivative supported away from the tips. This dense
subalgebra and compact resolvent give the indicated odd cycle.
The twisted index in this paper means precisely the pairing $\mu_f$
of this cycle. The analytic Mishchenko construction for the operator
of \cite{ALMP} is discussed in Theorem 5.4 and Corollary 5.5 there
for finitely generated groups. Our pairing uses the even-form
normalization in \eqref{eq:analytic}, as explained in \cref{rem:mult}.

\begin{remark}[Multiplicity]\label[remark]{rem:mult}
One must specify the operator as well as its ideal boundary conditions.
For example on all forms the two restrictions of $\ip B_{\mathcal W}S_g$
are intertwined by $S_g$ with opposite sign. In contrast, multiplying
this all-form operator by the parity grading gives two equivalent copies
of \eqref{eq:analytic}. These yield respectively zero and twice the
even-form class. We do not identify an unspecified full-form convention
with \eqref{eq:analytic} or divide an index by two.
\end{remark}

\subsection{Restriction to the common core}

\begin{lemma}[Locality on the common open core]\label[lemma]{lem:anloc}
The restrictions of $\Ka(X)$ and $\Ka(DM)$ to
$KK_1(C_0(\Int M),\C)$ agree.
\end{lemma}
\begin{proof}
We place the two operators on a single Hilbert space by identifying
their $L^2$ spaces on $O=\Int M$ and keeping separate summands
for the two exteriors. On each unused summand $C_0(O)$ acts by zero,
so extending the operator there by a self-adjoint operator with compact
resolvent adds a degenerate bounded cycle. Denote the two extensions
by $D_1,D_2$ and fix $\chi\in C^\infty_c(O)$.
On the closed double the operator domain is $H^1(DM)$, and
$\chi$ kills all unused summands. Hence
\[
 \chi\operatorname{Dom}(D_2)\subset H^1_c(O)
 \subset\operatorname{Dom}_{\min}(\An_X)\subset\operatorname{Dom}(D_1)
\]
by approximation with smooth compactly supported forms in $O$.
This includes the case of an empty complementary summand.
The first-order expressions agree on $O$, so
$K=D_1\chi-\chi D_2$ is bounded. For $z=\pm\ip a$, $a\ge1$, we have
\begin{equation}\label{eq:res}
 (D_1-z)^{-1}\chi-\chi(D_2-z)^{-1}
   =-(D_1-z)^{-1}K(D_2-z)^{-1}.
\end{equation}
The right side is compact with norm at most $\|K\|/a^2$. In the strong
integral for the bounded transform use
\[
 F(D)=D(1+D^2)^{-1/2}
 =\frac1\pi\int_0^\infty
 \left((D-\ip\sqrt{1+t^2})^{-1}+(D+\ip\sqrt{1+t^2})^{-1}\right)\,dt .
\]
The difference $F(D_1)\chi-\chi F(D_2)$ converges in norm as an integral
of compacts by \eqref{eq:res}. Subtract the compact commutator with
$F(D_2)$ and use density. Thus the two bounded transforms differ by
a locally compact operator for the common representation of $C_0(O)$.
The straight-line path is a Fredholm-module homotopy for this algebra.
\end{proof}

Restriction to $O$ factors as $\rho_Y q_*$ on $X$ and
$\rho_Y r_*$ on $DM$, where $\rho_Y:K_1(Y)\to KK_1(C_0(O),\C)$
is the basepoint splitting isomorphism. Thus \cref{lem:anloc} gives
\begin{equation}\label{eq:ana-collapse}
 q_*\Ka(X)=r_*\Ka(DM).
\end{equation}
Subtract \eqref{eq:ana-collapse} from \eqref{eq:collmain} to obtain
\begin{equation}\label{eq:residual}
 q_*(\Kc(X)-\Ka(X))=r_*(\Kc(DM)-\Ka(DM)).
\end{equation}
By injectivity the left side detects the entire difference on $X$.
To make the right side vanish it suffices to prove \cref{main:D}
on $DM$. We work from now until the end of \cref{sec:uniformDR}
on a closed smooth oriented manifold $N^{2s+1}$.

\subsection{The analytic path on a closed manifold}
We first identify the endpoint to which the discrete quotients
must be joined. The sign in $\ell_-$ fixes the direction of the
Cayley transform. Reversing both boundary exponentials in
\cref{lem:compression} negates both identifications and leaves the
compression formula unchanged.
\begin{lemma}[Analytic representative]\label[lemma]{lem:cay}
Let $N$ be a closed smooth oriented manifold of dimension $n=2s+1$ and
$\An_N=\ip BS_g|_{\ev}$ its odd signature operator. In a common very ample
module extend operators by the identity off the active space when
forming invertibles. Then $\ell_-([\An_N])$ has the representative
\begin{equation}\label{eq:caypath}
 V(t)=\cay(2^{-t}\An_N),\quad
 \cay(x)=\frac{x+\ip}{x-\ip}
       =-\exp(-2\ip\arctan x),\qquad t\ge0 .
\end{equation}
\end{lemma}
\begin{proof}
Take $F_t=(2/\pi)\arctan(2^{-t}\An_N)$. The difference $F_t-F_0$ is
compact for every $t$ by compact resolvent. On the active module $F_0$ differs from the bounded transform by
a compact operator since the two functions have the same limits at
both ends. The path is bounded and uniformly norm continuous by
the scalar derivative in $t$. For smooth
$a$ the commutator has norm at most $(2/\pi)2^{-t}\|[\An_N,a]\|$. Indeed
$\arctan x=\int_0^1 x(1+u^2x^2)^{-1}\,du$ in the strong functional
calculus. The integrand is the average of
$x(1\pm\ip ux)^{-1}$, whose commutators are bounded by the norm of
the commutator with $x$ by the resolvent identity. Each commutator
is compact by integrating away from zero and taking a norm limit.
Density treats continuous $a$. Also $F_t^2-1$ is a compact path
asymptotically commuting with functions. Thus $(1+F_t)/2\in D_L(\pi)$ lifts
the constant Paschke projection $(1+F_0)/2$ in the time-dependent
quotient $D_T(\pi)/C_T(\pi)$ of \cite[Theorem 4.4]{DWW} (in the
notation of \cref{lem:compression}), since $F_t-F_0\in C_T(\pi)$.
This difference need not belong to $C_L(\pi)$, since
$[F_t-F_0,a]\to-[F_0,a]$ in norm.
On any unused summand take the lift zero.
Exponentiating gives \eqref{eq:caypath}. In particular
$-\exp(+2\ip\arctan x)$ would give its inverse. We use the Cayley
quotient in the factorization at the end of \cite[\S5.2.2]{HR2}.
\end{proof}

\subsection{Uniform de Rham comparison on a closed manifold}\label{sec:uniformDR}

We use the de Rham comparison of Higson and Roe \cite[\S5.3]{HR2}
in the localization setting of \cite[Lemmas 4.1 and 4.3]{LXY}.
An equality of higher indices as in \cite[Theorem 4.14]{HSX} alone
would leave the first example of this paper undecided. We seek
paths on late slices that compare the two classes on $N$ itself.

The difficulty is already visible in a sequence of two-dimensional
complexes. At every level the differential below is invertible, yet
the Hilbert direct sum fails to be exact. Consider
\[
 d_j=\begin{pmatrix}1&1\\0&2^{-j}\end{pmatrix},\qquad
 u_j=\begin{pmatrix}0\\2^{-j}\end{pmatrix}\quad(j\ge1).
\]
Although $(u_j)$ is square summable, the unique primitives
$d_j^{-1}u_j=(-1,1)^{\mathsf T}$ are not. Their squared norms have
partial sums $2N$, while those of the data are bounded by $1/3$.

We therefore need homotopies that produce actual square-summable
primitives on the full sum. First we construct smooth Whitney maps
with uniform estimates in rescaled metrics. Smoothing before integration
then gives a bounded comparison in the opposite direction. Together
these maps will make the duality cone exact on the full sum, yielding
the uniform inverse bound required to compare the even quotients by
\cref{lem:late}.

Fix a finite smooth triangulation of $N$ compatible with its PL
structure, and refine as in \cref{lem:mesh}. Write
$g_j=2^{2j}g$, $B_j^{\rm dR}=d+d_j^*$ for the metric $g_j$,
$\Delta_j=(B_j^{\rm dR})^2$, and $\delta_j=b_j^*$ on simplicial
cochains $C_j^\bullet$. We use simplex bases to identify chains with
cochains as Hilbert spaces. In this subsection uniform distances,
volumes, derivatives and form norms refer to $g_j$.
Thus a simplex at level $j$ has size comparable to one in $g_j$.

We detail the uniform estimates. The manifolds $(N,g_j)$ have a
common positive injectivity radius lower bound and uniform curvature
bounds of every order. In normal coordinates of fixed small radius,
metric coefficients and inverse coefficients have bounded derivatives of
each fixed order uniformly. Equivalently one can shrink the original
finite coordinate charts at rate $2^{-j}$ and rescale. On each top
simplex the parametrization from the reference simplex and its inverse
on the image have uniform bounds on first derivatives. This follows
from the signed permutations in \cref{lem:mesh} and the fixed smooth
embeddings of the original closed simplices. Higher derivatives of the
parametrizations are bounded as well. Volumes and overlap counts on
fixed-radius balls are uniformly bounded. Fix an even integer
$k>n/2$. Interior elliptic estimates and Sobolev embedding give
\begin{equation}\label{eq:trace}
 \sum_{\sigma\ {\rm top}}\|\omega\|_{C^0(\sigma,g_j)}^2
       \le C_k\|(1+\Delta_j)^{k/2}\omega\|_2^2 .
\end{equation}
Indeed cover each simplex by a bounded number of the smaller coordinate
balls, apply the estimates on doubled balls, and sum using bounded
overlap, using integer powers of $1+\Delta_j$.
These estimates hold first for smooth forms. Below they are used
only on smooth outputs. Integration $R_j$ over oriented simplices,
including evaluation at vertices, is therefore bounded on this
Sobolev space. In fact each face integral is bounded by the supremum
on one incident top simplex times a uniformly bounded volume, and
each top simplex is used a bounded number of times. We do not apply
$R_j$ directly to arbitrary $L^2$ forms.

\begin{lemma}[Uniform Whitney maps]\label[lemma]{lem:whitney}
There are smooth cochain maps $W_j:C_j^\bullet\to\Omega^\bullet(N)$
with $R_jW_j=1$, supported in the incident stars and uniformly bounded
into the Sobolev spaces of every fixed order. On smooth forms there are
degree $-1$ operators $H_j$ such that, in the weak de Rham complex,
\begin{equation}\label{eq:whom}
 1-W_jR_j=dH_j+H_jd,\qquad
 \|H_j\omega\|_2^2\le C\sum_{\sigma\ {\rm top}}
                          \|\omega\|_{C^0(\sigma,g_j)}^2.
\end{equation}
\end{lemma}
\begin{proof}
The usual barycentric coordinates have the correct behavior on
faces but lack smoothness across them. We construct smooth functions
with the same support property. Suppressing $j$, the piecewise
affine vertex functions are uniformly Lipschitz and have maximum
at least $1/(n+1)$ at every point. Thus the open stars have a uniform
Lebesgue number. Take small normal balls about a separated net and
smooth cutoffs equal to one on smaller balls still covering $N$.
After normalizing by their sum, group the functions according to
a vertex whose open star contains the enlarged ball. Packing bounds
the overlap, so the resulting partition $\sum_v\phi_v=1$ has uniform
bounds on every fixed derivative. On a face only its vertices occur.

For $\sigma=[v_0,\ldots,v_p]$ set
\[
 W\sigma^\vee=p!\sum_{i=0}^p(-1)^i\phi_{v_i}\,
 d\phi_{v_0}\wedge\cdots\widehat{d\phi_{v_i}}\cdots\wedge d\phi_{v_p}.
\]
On each simplex this is $\Phi^* W^0\sigma^\vee$, where $W^0$ is the
usual affine Whitney map and $\Phi$ has barycentric coordinates
$(\phi_v)$. It preserves every face and is homotopic to the identity
through the straight segment in barycentric coordinates. Hence $\Phi$
has relative degree one on each oriented simplex. The Whitney
differential formula and integration in top degree on each face give
$dW=W\delta$ and $RW=1$. The support, derivative and overlap bounds
give the asserted Sobolev bounds by summing the local estimates.

For the simplicial de Rham construction see \cite{Dupont}.
On a reference simplex the Dupont homotopy $H^0$ \cite{Dupont78} with
sign chosen for $1-W^0R$ commutes with face restriction.
In \cite[Theorem 3.8]{Dup} the identity is given on polynomial forms.
Each term is multiplication by a fixed Whitney form after successive
integrations of the pullbacks under straight contractions to vertices.
There are finitely many terms in each dimension, and these operations
are bounded in $C^0$ on the reference simplex and continuous in $C^1$.
Polynomial approximation in $C^1$ on a simplex (extend to a box and
use Bernstein polynomials) extends the identity to smooth forms.
To pass from the affine map to its smooth replacement, let $L$
be the integration homotopy for $1-\Phi^*$ on each simplex. The correction
is determined by
\[
 1-WR=(1-W^0R)+(1-\Phi^*)W^0R,
 \qquad H=H^0+LW^0R .
\]
The straight homotopy defining $L$ has uniformly bounded derivatives
in space and time, so the $C^0$ bound persists on every scaled simplex. Tangential
restrictions agree across faces. Integration by parts on the top
simplices cancels the interior face terms, giving the weak identity
and the stated norm estimate after summation.
\end{proof}

\begin{lemma}[Uniform comparison of complexes]\label[lemma]{lem:smooth}
Choose a real even Schwartz function $f$ with smooth compactly supported
Fourier transform and $f(0)=1$. Write
\[
 E_j=f(B_j^{\rm dR}),\qquad I_j=R_jE_j,\qquad A_j=I_j^* .
\]
The $I_j$ and $W_j$ give bounded inverse cochain equivalences on the
Hilbert direct sums, with the closed direct-sum differential. Each $I_j$
has propagation bounded independently of $j$ in the scaled metrics.
With $T_j$ the simplicial duality and $T_{g_j}=\star_{g_j}$, the operators
$\bigoplus_j A_jT_jA_j^*$ and $\bigoplus_j T_{g_j}$ induce the same
map from cohomology to homology on the direct sum, with chain
differential $\bigoplus_j d_j^*$ on forms, and likewise for the phased
dualities $\bigoplus_j A_j S_j A_j^*$ and $\bigoplus_j S_{g_j}$.
Here and below we take homology modulo actual images, without closing them.
\end{lemma}
\begin{proof}
\proofpart{Smoothing and the two homotopies}
Write $B=B_j^{\rm dR}$ and omit indices temporarily. Evenness
makes $E$ a function of $\Delta$ and gives
degree preservation and commutation of $E$ with $d$ on its domain.
The spectral theorem and \eqref{eq:trace} give uniform bounds for
$I$ and $HE$. Stokes' formula gives $I\circ d=\delta\circ I$, where $I$ denotes
the integration map after smoothing. The wave group for the Hodge
operator has propagation at most the absolute time, by its unit
principal-symbol bound. Fourier inversion gives a fixed propagation
bound for $E$, and integration adds at most one simplex diameter.

Let $Q$ be the degree-lowering part of $\psi(B)$, where
$\psi(x)=(1-f(x))/x$ is continued by zero at $0$. Equivalently,
$Q=d^*(1-E)/\Delta$ with the spectral multiplier set to zero on
harmonic forms. Since $\psi$ and $x\psi(x)$ are bounded,
$Q$ is uniformly bounded on $L^2$ and in every fixed graph Sobolev
norm of $1+\Delta$. Let $\Pi_{\rm ex},\Pi_{\rm coex}$ be the levelwise
orthogonal projections onto exact and coexact forms. On each positive
eigenspace of $\Delta$ the Hodge splitting gives
\[
 dQ=(1-E)\Pi_{\rm ex},\qquad Qd=(1-E)\Pi_{\rm coex}.
\]
Both right sides vanish on harmonic forms and are uniformly bounded.
Spectral truncation and closedness of $d$ give
$Q(L^2)\subset\operatorname{Dom}d$ and $dQ+Qd=1-E$ on
$\operatorname{Dom}d$. In particular $RQW$ is uniformly bounded by
\eqref{eq:trace} and \cref{lem:whitney}. In fact $QW$ lies in all
graph Sobolev spaces and is smooth by
elliptic regularity, so that Stokes' formula applies to it. We obtain
\begin{equation}\label{eq:inverses}
 \begin{aligned}
  1-WI&=d(Q+HE)+(Q+HE)d,\\
  1-IW&=\delta(RQW)+(RQW)\delta .
 \end{aligned}
\end{equation}
For the second identity apply $R$ to $(1-E)W$ and use $RW=1$.
For the first, \eqref{eq:whom} applies to $E\omega$.

\proofpart{Control of the graph domains}
Write $G_j=Q_j+H_jE_j$, $P_j=W_jI_j$. The weak identity in
\eqref{eq:inverses} shows that for $u_j\in\operatorname{Dom}d_j$
the distributional derivative of $G_ju_j$ is
$(1-P_j)u_j-G_jd_ju_j\in L^2$. On a closed manifold this puts
$G_ju_j$ in $\operatorname{Dom}d_j$. For every finite set of levels
$F$ we have
\[
 \sum_{j\in F}\|d_jG_ju_j\|^2
 \le 2\sup_j\|1-P_j\|^2\sum_{j\in F}\|u_j\|^2
    +2\sup_j\|G_j\|^2\sum_{j\in F}\|d_ju_j\|^2 .
\]
Both suprema are finite. From now on write $G,P,d,I,W,\delta$ for the
direct sums. The estimate gives $G\operatorname{Dom}d\subset
\operatorname{Dom}d$. Also $W$ maps into this domain since $dW=W\delta$
and $\delta$ is bounded. Thus for every cocycle $u$, $u-WIu$ has the
square-summable primitive $Gu$. This is exactly what failed in the
two-dimensional example above.

To pass to chains, take $u\in\operatorname{Dom}d$ and
$\eta\in\operatorname{Dom}d^*$. The first identity of
\eqref{eq:inverses} gives
\[
 \langle du,G^*\eta\rangle
 =\langle u,(1-P^*)\eta-G^*d^*\eta\rangle .
\]
Hence $G^*\eta\in\operatorname{Dom}d^*$ and
$1-P^*=G^*d^*+d^*G^*$ there. Similarly $Id=\delta I$ gives
$I^*(\bigoplus C_j^\bullet)\subset\operatorname{Dom}d^*$
and $d^*I^*=I^*\delta^*$. Taking adjoints of $dW=W\delta$
on $\operatorname{Dom}d^*$ completes the inverse chain equivalences.

\proofpart{Compatibility with duality}
To compare the two dualities, return to one level. On an oriented
simplex $\sigma$ the wedge product defines a diagonal $\Delta_W$
by its values on elementary real cochains $\alpha,\beta$ of
complementary degrees,
\begin{equation}\label{eq:whitdiag}
 (\alpha\otimes\beta)(\Delta_W\sigma)=\int_\sigma W\alpha\wedge W\beta .
\end{equation}
This uses only faces of $\sigma$. Relative degree one for $\Phi$
shows the coefficients are exactly the affine Whitney integrals.
Stokes and the Leibniz rule give a chain map. It agrees with $\aw$
on vertices. The simplex-carried induction of \cref{sec:duality}
gives a tensor homotopy on finitely many reference faces, with bounded
coefficients. Evaluation on the fundamental chain and bounded
incidence give a uniformly bounded homotopy of the cap operators.
With the real matrices complexified, the operator of
\eqref{eq:whitdiag} on the fundamental chain is $W^*T_gW$,
with adjoints and star taken in $g_j$, since $\langle\star W\alpha,W\beta\rangle=\int W\alpha\wedge W\beta$ on real forms.
Consequently $I^*TI$ induces the same map as
$(WI)^*T_g(WI)$ on the direct sum. By \eqref{eq:inverses} the latter
induces the map of $T_g$.

\proofpart{The phased homotopy}
For use in the linear part of the rotation, keep the homotopy
explicit. Write $b=d^*$ and let $S_g$ denote the direct sum of the
phased stars. Then
\begin{equation*}
 S_g-P^*S_gP=bL-Ld,\qquad
 L=G^*S_g-P^*S_gG .
\end{equation*}
Expand $(1-P^*)S_g+P^*S_g(1-P)$ using \eqref{eq:inverses} and
$bS_g=-S_gd$. For $u\in\operatorname{Dom}d$, both terms of $Lu$
belong to $\operatorname{Dom}b$ by the adjoint argument above and
the star identity. The finite simplex homotopies, phased as after
\eqref{eq:signature}, give a uniformly bounded $L_0$ with
$S_{\rm simp}-W^*S_gW=\delta^*L_0-L_0\delta$.
Pulling back by $I$ now yields, on $\operatorname{Dom}d$,
\[
 S_g-I^*S_{\rm simp}I=b(L-I^*L_0I)-(L-I^*L_0I)d .
\]
The added term maps into $\operatorname{Dom}b$ by the adjoint
calculation above. No closed-range assumption on $d$ has been used.
\end{proof}

\begin{proof}[Proof of \cref{main:D}]
The comparison now follows the rotation of \cref{sec:loc}, with
$J=I^*=\bigoplus_j A_j$ in place of subdivision. In
$(-S_{\rm simp})\oplus S_g$ we first move $S_g$ linearly to
$JS_{\rm simp}J^*$, then rotate as in \eqref{eq:rotate}. Two
different scales enter the argument. We prove invertibility on the
full sum to get a bound independent of the level. Compactness and
the commutator test \eqref{eq:comm-test} are then checked level by level.

\proofpart{1. Exactness on the full direct sum}
We check the domains and exactness before estimating inverses. Put
$\mathfrak b=(\bigoplus b_j)\oplus(\bigoplus d_j^*)$ with its
graph domain. Thus $\mathcal B=\mathfrak b+\mathfrak b^*$ on the
intersection of the two domains. Testing on finitely supported vectors
identifies the adjoint with the sum of the adjoints on its graph
domain. The equality
$\|\mathcal B u\|^2=\|\mathfrak b u\|^2+\|\mathfrak b^*u\|^2$
on finite sums identifies the intersection with the domain of the
sum of the Hodge operators by truncation. In the form block $J=I^*$ maps
simplicial chains to $\operatorname{Dom}d^*$, with $d^*J=Jb$,
and $J^*=I$ maps $\operatorname{Dom}d$ to simplicial cochains.
The phased star exchanges the two form domains. Each linear or
rotated matrix $D'$ is bounded and self-adjoint, maps
$\operatorname{Dom}\mathfrak b^*$
into $\operatorname{Dom}\mathfrak b$ and satisfies
$\mathfrak bD'=-D'\mathfrak b^*$ there. At the linear stage the two
endpoints induce the same map by \cref{lem:smooth}. This is an
isomorphism. The phased star squares to one and exchanges the graph
domains. On the simplicial side \cref{thm:uniform} gives a bounded
contraction on the sum, preserved by the diagonal change of phase
in the proof of \cref{lem:gap}. At the rotation
stage both outer maps in the congruence are homology isomorphisms for
their respective differentials, and the scalar matrix squares to one.
Thus $D'$ induces an isomorphism from the homology of $-\mathfrak b^*$
to that of $\mathfrak b$ throughout.

On the two copies of the total space form the closed differential
\[
 \partial_{D'}=\begin{pmatrix}\mathfrak b&D'\\0&\mathfrak b^*\end{pmatrix},
 \qquad
 \operatorname{Dom}\partial_{D'}=
 \operatorname{Dom}\mathfrak b\oplus\operatorname{Dom}\mathfrak b^* .
\]
The bounded off-diagonal entry preserves closedness, and the preceding
domain identities give $\im\partial_{D'}\subset\ker\partial_{D'}$.
If $(x,y)$ is a cycle, then $\mathfrak b^*y=0$ and
$D'y=-\mathfrak b x$. Injectivity on unreduced homology gives
$y=\mathfrak b^*z$. Now $\mathfrak b(x-D'z)=0$, so surjectivity gives
$x-D'z=\mathfrak b w+D'v$ with $\mathfrak b^*v=0$. Consequently
\[
                 (x,y)=\partial_{D'}(w,z+v).
\]
All primitives here belong to the indicated domains on the full
sum. In particular the image is closed, even though the image of the
original direct-sum differential need not be closed. The adjoint has the two domains interchanged, so the cone
Hodge operator on $(\operatorname{Dom}\mathcal B)^{\oplus 2}$ is
$\left(\begin{smallmatrix}\mathcal B&D'\\ D'&\mathcal B\end{smallmatrix}\right)$.
It is self-adjoint as a bounded self-adjoint perturbation of
$\mathcal B\oplus\mathcal B$. The unitary change to diagonal and
anti-diagonal coordinates preserves this domain.

\proofpart{2. A uniform inverse bound}
The exact closed cone has an invertible Hodge operator
\cite[Proposition 5.2]{HR1}. Indeed the differential and its adjoint
have closed range, so each is bounded below on the part of its
domain orthogonal to its kernel. By exactness the Hilbert space is
$\ker\partial_{D'}\oplus\ker\partial_{D'}^*$. For a vector in the
intersection of the two domains, each component lies in both
domains by subtraction. The differential controls the second component
and the adjoint controls the first. Their outputs are orthogonal,
giving a lower bound for the cone Hodge operator on the full sum.
Self-adjointness then gives surjectivity.
Thus both $\mathcal B\pm D'$ are invertible with bounds independent
of the level. Bounded norm-continuous variation of $D'$ and a finite
cover of the parameter interval give one inverse bound throughout.
The last phase is a unitary conjugation of the numerator by a unitary
commuting with $\mathcal B$, with denominator fixed.

\proofpart{3. Compactness at each level}
At level $j$ write the quotient on the full graded space as
\[
 \mathcal U_j=(\mathcal B_j+E_j')Z_j^{-1}
     =1+(E_j'-F_j')Z_j^{-1},\qquad Z_j=\mathcal B_j+F_j' .
\]
Here $E_j'=D'_j$, $F_j'=-D'_j$ until the last stage, where
$E_j'=V_tD_{*,j}V_t^*$ and $F_j'=-D_{*,j}$. The map $Z_j^{-1}$
is bounded into the graph domain since
$\mathcal B_jZ_j^{-1}=1-F_j'Z_j^{-1}$. At a fixed level this domain
embeds compactly by compact resolvent on the closed manifold and
finite dimensionality of the simplicial part. Thus $\mathcal U_j-1$ is compact.
Interchanging $E_j',F_j'$ treats the inverse. In the last stage $V_t$
preserves $\operatorname{Dom}(\mathcal B_j)$ and commutes with
$\mathcal B_j$, so $\mathcal B_j+E_j'=V_t(\mathcal B_j+D_{*,j})V_t^*$
satisfies the same uniform inverse bound. Both $\mathcal U_j$ and
$\mathcal U_j^{-1}$ are uniformly bounded. For norm continuity in the
first two stages, apply the resolvent identity to the bounded
variation of $D'_j$. In the third stage $Z_j$ is fixed and
$V_t D_{*,j}V_t^*$ varies norm continuously.

\proofpart{4. Commutators along the paths}
Let $a$ be smooth on $N$, acting by values at the discrete labels and by
multiplication on forms. It preserves the Hodge domain. We have
$\|[\mathcal B_j,a]\|=O_a(2^{-j})$ by bounded incidence and mesh
on the simplicial side and the first-order commutator in the scaled
metric on forms. The star commutes with $a$. The simplicial duality
and $A_j,A_j^*$ have uniformly bounded norm and propagation
$O(2^{-j})$ in the original metric by \cref{thm:uniform,lem:smooth}.
Apply the interval estimate following \cref{lem:late} on the sum
of the two representations, also for the rectangular blocks.
This gives vanishing commutators for each of these maps and hence
uniformly for $E_j',F_j'$ throughout the three stages. The final
phase commutes with $a$. Since $Z_j^{-1}$ takes values in the
domain preserved by $a$, the inverse commutator identity gives
\[
 [\mathcal U_j,a]=[E_j'-F_j',a]Z_j^{-1}
   -(E_j'-F_j')Z_j^{-1}[\mathcal B_j+F_j',a]Z_j^{-1}.
\]
Consequently these commutators tend to zero uniformly along the paths.
Restrict to even degrees, multiply by $\diag(U_j,1)$ and reverse as
in \cref{sec:loc}. The extra factor is a localization slice and its
commutators tend to zero. Uniform boundedness now permits approximation
of any continuous function by smooth functions.

\proofpart{5. Identifying the endpoint}
At the de Rham endpoint
$(\ip BS_g\pm\ip)=(B\pm S_g)\ip S_g$ gives the even-form Cayley
transform. Under the isometry from $g$ to $g_j$ multiplying $p$-forms
by $2^{j(p-n/2)}$, the Hodge operator pulls back to $2^{-j}B_g$
and the phased star to $S_g$. The rescaling preserves parity and
commutes with multiplication by $C(N)$. Pulling the paths back to
the fixed form space $L^2(\Omega^{\ev}(N),g)$ therefore preserves
compactness, the uniform bounds and \eqref{eq:comm-test}. Their
de Rham endpoint is $V(j)$ of \cref{lem:cay}.

Take the countable amplification of the sum of the discrete and
even-form representations. Use the prescribed discrete level and
one fixed form copy, extending by identities elsewhere. The ample
representations are absorbing, and the intertwining inclusions give
the standard identifications on localization $K$-theory
\cite[Theorem 2.2, Lemmas 3.2 and 3.4, Corollary 3.5]{DWW}.
Thus the endpoints represent the slices of \cref{prop:path,lem:cay}.
Applying \cref{lem:late} at $t_j=j$ completes the proof.
\end{proof}

\subsection{The singular space and its indices}
We return to the two restrictions in \eqref{eq:residual}. The
comparison on the double now applies without relating the chosen
markings to the analytic domains at the tips.
\begin{proof}[Proof of \cref{main:E}]
The doubled smooth triangulation fixed above induces the required PL
structure. By \cref{prop:ind,main:D} the right side of
\eqref{eq:residual} vanishes.
Injectivity of $q_*$ gives the first equality of \eqref{eq:anmain}.
The second follows by \cref{prop:asm}.
\end{proof}

\begin{remark}[What the double detects]\label[remark]{rem:indexproof}
Write $f\simeq gq$ and $f_D=gr$ as in \cref{cor:double}. Even before
applying \cref{main:D}, analytic locality gives
$\mu_f(\Ka(X))=\mu_g(q_*\Ka(X))=\mu_{f_D}(\Ka(DM))$ by naturality.
Together with finite cutting this gives
\[
 \Sign_\Ga(X,\LK,f)-\mu_f(\Ka(X))
 =\Sign_\Ga(DM,f_D)-\mu_{f_D}(\Ka(DM)).
\]
This identity also gives a direct route to homotopy invariance of
the analytic index. In the setting of \cref{cor:analytic}, choose
$f'\simeq g'q'$ first and take $g=g'\bar h$, where
$\bar h:Y\to Y'$ is induced by $h$. Then $gq\simeq f$ and
$gr=g'r'Dh$ for the doubled map $Dh$. Gluing along boundary
cofibrations makes $Dh$ a homotopy equivalence, of degree one on
each matched component by relative orientation. Closed higher
signature invariance \cite[Theorems 4.12 and 4.14]{HSX} applies to
these compatible maps. Such an argument tests only the indicated
pairings. Equality of classes on the double also controls what
those pairings cannot see.
\end{remark}

All smoothing and integration in \cref{lem:smooth} took place on the
closed manifold. The comparison of classes in \eqref{eq:anmain}
requires no chain equivalence on a singular star of the kind considered
in \cite[Theorem 5.3]{Liu}.

\begin{proof}[Proof of \cref{cor:analytic}]
By \cref{main:B,main:E} the analytic class is the PL class of the
oriented pair. Under a PL isomorphism we can transport the entire
ordered tower, including its markings, bases and local choices.
The matrices are unchanged and their labels are pushed forward by
$\hat h$, which gives the asserted naturality. For a homotopy
equivalence, transport rational markings by the boundary maps,
which preserve the intersection forms. Apply \cref{main:C} with
these markings and then use independence to change the target
markings. Now \cref{main:E} gives the equality of the pairings.
\end{proof}

\section{What the signature class detects}\label{sec:examples}

We follow a single class along
\[
 \Kc(X)\ \in\ K_1(X)\xrightarrow{\ f_*\ }K_1(B\Ga)
             \xrightarrow{\ \mu_\Ga\ }K_1(\A).
\]
For groups with torsion the middle term here is ordinary
$K$-homology of $B\Ga$, distinct from the equivariant domain for
proper actions. A ball detects the first class, a winding number
detects the second, and the six-skeleton of the classifying space
detects the third.
We take $f$ to classify the universal cover in each example, and
also examine arbitrary covers when all higher indices vanish.

\subsection{Two markings on a suspension}\label{sec:suspension}
For $X=\Sigma F$ with markings $L_0,L_1$, collapsing the intervening
cylinder to the equator identifies the two end maps with the same
inclusion of $C(F)$. Since the collapse is a homotopy equivalence
on the core, comparison of the defining cone sequences gives the
following model up to chain equivalence,
\[
 K=\Cone\big(E(F,L_0)\oplus E(F,L_1)\xrightarrow{\, +\,}C(F)\big).
\]
For $F=T^2$ the exact sequence gives
\[
 H_1(K)=H/(L_0+L_1),\qquad
 H_2(K)=\ker(L_0\oplus L_1\to H)\cong L_0\cap L_1.
\]
Here the sum of the top link groups surjects onto $H_2(F)$.
With $t$ triangles on each link, $B_1(F)$ has dimension $t-1$.
For equal lines, \cref{prop:defect} gives $b_2(K^-)=2t-1$.
Barycentrically subdividing the whole suspension replaces the actual
vertex link by its barycentric subdivision, so this number becomes
$12t-1$. This is a failure of finite subdivision invariance for $K^-$.

For an explicit realization take the periodic $3$ by $3$ grid, with
the diagonal from $(i,j)$ to $(i+1,j+1)$ in each square, indices
modulo $3$. It has $9$ vertices, $27$ edges and $18$ triangles.
Write $x,y$ for the coordinate generators and use them to label their lines. In the first row the arrow
means one barycentric subdivision. The last two rows will be computed
below, separately from the finite chain calculation.
\begin{center}
\begin{tabular}{@{}lcc@{}}
\toprule
Quantity on $\Sigma T^2$ & $(x,x)$ & $(x,y)$\\
\midrule
$b_2(K^-)$, $18\to108$ triangles per link
  & $35\to215$ & $34\to214$\\
$(b_1(K),b_2(K))$ & $(1,1)$ & $(0,0)$\\
Cap ranks in degrees $0,1,2,3$ & $(1,1,1,1)$ & $(1,0,0,1)$\\
\midrule
$|\langle\beta,\Kc(X)\rangle|$ & $2$ & $2$\\
$\mu_f(\Kc(X))$ for every $f:X\to B\Ga$ & $0$ & $0$\\
\bottomrule
\end{tabular}
\end{center}
The calculation can be made without a choice of complementary
Lagrangian. Compute $Z_{L}$ as the nullspace of the boundary together
with the transverse period. Split each $D$ rationally into homology
representatives and boundary pairs, with $bh+hb=1-\pi_H$. For
$A_F=(p\otimes p)\aw z$, a primitive is
\[
 \tfrac12(1+\tau)(h\otimes1+\pi_H\otimes h)A_F .
\]
Here $(\pi_H\otimes h)(x\otimes y)=(-1)^{|x|}\pi_Hx\otimes hy$,
and $(\pi_H\otimes\pi_H)A_F=0$ by \cref{lem:obstruction}.
The difference of the two primitives is a global tensor in the
common-equator model, up to the overall orientation. To see compatibility
with the cylinder model, triangulate the cylinder by prisms with the
usual staircase triangulation and lexicographic order on $(v_i,t)$,
vertex first and $0<1$. Projection is weakly order-preserving.
The fundamental chain
projects to zero in dimension three, and diagonal naturality gives
the stated difference. By \cref{prop:global} the induced cap ranks
are the corresponding Betti numbers. The two complexes have different
homology. We now test their common signature class away from the caps.

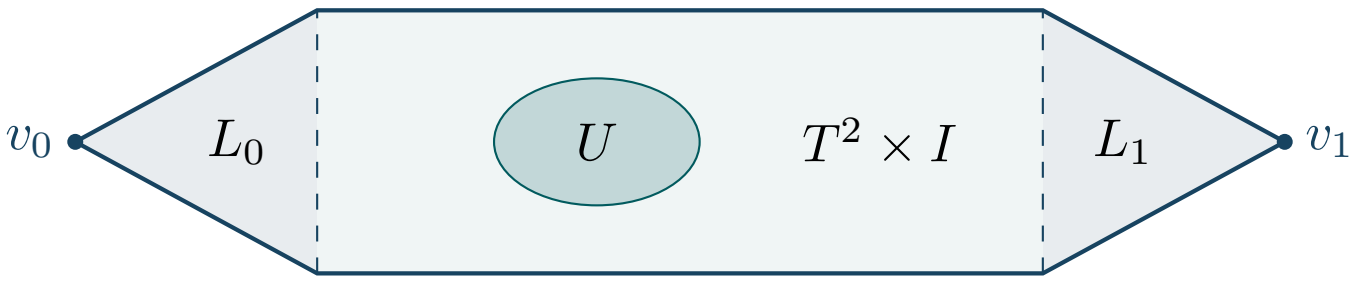
\begin{figure}[ht]
\centering
\begin{tikzpicture}[x=1cm,y=1cm,>=stealth,font=\small]
\fill[ink!10] (-4,0)--(-2.4,.87)--(-2.4,-.87)--cycle
              (4,0)--(2.4,.87)--(2.4,-.87)--cycle;
\fill[sea!6] (-2.4,-.87) rectangle (2.4,.87);
\draw[ink,thick] (-4,0)--(-2.4,.87)--(2.4,.87)--(4,0)--(2.4,-.87)--(-2.4,-.87)--cycle;
\foreach \x in {-2.4,2.4}{\draw[ink,dashed] (\x,-.87)--(\x,.87);}
\fill[ink] (-4,0) circle (1.5pt) node[left] {$v_0$};
\fill[ink] (4,0) circle (1.5pt) node[right] {$v_1$};
\filldraw[draw=sea,fill=sea!24] (-.55,0) ellipse (.68 and .42);
\node at (-.55,0) {$U$};
\node at (1.32,0) {$T^2\times I$};
\node at (-2.93,0) {$L_0$};
\node at (2.93,0) {$L_1$};
\end{tikzpicture}
\caption{The two markings control the caps. The Bott class comes
from a ball $U$ disjoint from both caps.}\label{fig:bott}
\end{figure}

\smallskip
\noindent\emph{The class seen from the middle of the cylinder.}
Let $M=T^2\times[0,1]$, so $DM=T^3$. The marked chains differ
at the two ends, whereas the test class can be supported entirely
inside the common cylinder (\cref{fig:bott}).

Take a product $U$ of three
small open arcs inside $\Int M$ in the double. The external product
of the three compactly supported degree-one generators is a Bott
generator on $U$. Extend by zero to $Y=M/\dd M$ to obtain $\beta_Y$.
Then $\beta=q^*\beta_Y$ is the extension on $X$, and
$r^*\beta_Y=u_1u_2u_3$ on $T^3$, where the $u_i$ are the coordinate
generators of $K^1$. Indeed a winding-one unitary on an arc extends
by $1$ on the rest of its circle. Naturality and \cref{main:B} give
\[
 \langle\beta,\Kc(X)\rangle
 =\langle\beta_Y,q_*\Kc(X)\rangle
 =\langle u_1u_2u_3,\Kc(T^3)\rangle .
\]

We can compute the number on the double independently of
\cref{main:D,main:E}. The essential choice is the universal
cover classified by $h:T^3\to B\Z^3$, which has nontrivial holonomy
in all three directions. Every $f_D$ in \cref{cor:double} is constant
on the second half of $DM$, hence trivial on the two torus directions.
We use $h$ solely to evaluate the pairing with $r^*\beta_Y$.
After Fourier transform write $\widehat u_i$ for the generators on
the character torus $\widehat T^3$. The universal Mishchenko line
becomes the Poincar\'e line on $T^3\times\widehat T^3$, with class
\[
 [\mathcal V_h]=\prod_{i=1}^3(1+\varepsilon u_i\widehat u_i),
 \qquad \varepsilon\in\{\pm1\}.
\]
For a single circle the clutching function is the dual coordinate
or its inverse. The reduced class is its suspension, giving the
indicated mixed term. Tensoring the three pulled-back lines gives the
formula. By the K\"unneth formula the torus $K$-ring is the exterior algebra on the
coordinate classes. The coefficient of
$\widehat u_1\widehat u_2\widehat u_3$ in $\mu_h(x)$ is precisely
$\pm\langle u_1u_2u_3,x\rangle$. Only the product of all three mixed
terms contributes.

By \cref{prop:asm} the index for $x=\Kc(T^3)$ is the closed
combinatorial signature. Its cubical computation in
\S\ref{sec:torus} gives two copies of the same compactly supported
Bott generator on the character torus. The computation of that
combinatorial class uses only the lifted cellular complex and its
Cayley matrix. In particular,
\[
 \mu_h(\Kc(T^3))=\pm2\,\widehat u_1\widehat u_2\widehat u_3,
 \qquad |\langle\beta,\Kc(X)\rangle|=2 .
\]
The splitting $\Sigma T^2\simeq S^2\vee S^2\vee S^3$ gives
$K_1(X)\cong\Z$. The collapse to $U^+\cong S^3$ has degree one up
to orientation on the top summand, as seen on the fundamental class
at an interior point of $U$. The two $S^2$ summands have zero odd
$K$-groups, and the Bott pairing on $S^3$ is unimodular.
Thus $\beta$ is primitive and the common signature class is twice
a generator up to sign.

In contrast, any $f:X\to B\Ga$ is null-homotopic since $X$ is simply
connected. The push-forward itself factors through $K_1(\mathrm{pt})=0$.
The information is lost on pushing forward to $B\Ga$, before applying
assembly. The cover used on $T^3$ above does not descend from $X$.

The same multiplicity follows from the circle calculation and the
product formula in \cite[Paragraph 2.13 and \S\S4.5--4.6]{HSX}. See also \cite[Lemma 6]{RW}.
The product of the first two circle classes contributes a
factor of two. The resulting torus is even-dimensional, so the third
circle contributes no further factor.

\begin{remark}[An image of order two]\label[remark]{rem:torsion}
Let $c:\Sigma T^2\to S^3$ collapse the complement of $U$ and
let $i:S^3\to P$ include the target sphere in the cofiber of the
degree-four self-map of $S^3$. The cofiber sequence gives
$\widetilde K_1(P)=\Z/4$, with $i_*$ reduction modulo four.
Thus $(ic)_*\Kc(\Sigma T^2)=2\bmod 4$, which vanishes after
inverting $2$. This is a torsion image of a class in the free group
$K_1(\Sigma T^2)$. It does not distinguish the two signs.
\end{remark}

\subsection{The multiplicity on the double}\label{sec:torus}
The factor of two in this pairing depends on the signs of the
two Clifford summands. We determine them from the finite matrices
before checking the answer on forms. For $s=1$ use the unit flat
three-torus with its universal cover, the ordered coordinates
$z_j=e^{\ip\theta_j}$ on its dual torus and the normalization
\[
 \nu_3(U)=\frac{1}{24\pi^2}\int\operatorname{tr}\big((U^{-1}dU)^3\big).
\]

On the lifted product cells use the exterior basis $e_A$, indexed by
subsets of $\{1,2,3\}$ in increasing order. Write $\epsilon_j$ for
exterior multiplication, $\iota_j=\epsilon_j^*$, $z_A=\prod_{j\in A}z_j$
and $\sigma_A$ for the sign of the list $(A,A^c)$. The product of the
three edge diagonals $x\otimes e+e\otimes xz_j$ used in
\cref{sec:criterion}, followed by symmetrization, gives
\[
 b=\sum_j(z_j-1)\iota_j,\qquad
 T e_A=\sigma_A\,\frac{z_A+z_{A^c}^{-1}}{2}\,e_{A^c}.
\]
Indeed the right factors acquire the endpoint translations indexed
by $A$, and flipping interchanges the two sets and conjugates the
translations. Symmetrizing on the individual circles first replaces
the fraction by
$2^{-3}\prod_{j\in A}(1+z_j)
 \prod_{j\notin A}(1+z_j^{-1})$.
Both choices give the simplicial class. To see this, subdivide the
lifted cubes equivariantly into simplices fine enough to triangulate
the quotient. The cellular subdivision map is a chain equivalence
by the relative cell filtration of \cref{lem:blocks}. In a lifted
$k$-cube $Q$ the graded comparison sends $\Q[k]$ to the relative
fundamental chain in $C(\sd Q,\sd\partial Q)$, where $\sd$ denotes
the chosen triangulation. In the tensor square of each such lifted
cube the two diagonals agree up to homotopy by the induction on faces
of \cref{prop:sd}. Translate the fillings before taking coinvariants,
so no embedded-cell condition on the quotient cube is needed.

Let $B=b+b^*$ and phase $T$ as in \eqref{eq:signature}. Set
$Z=z_1z_2z_3$ and $S_0=S(1,1,1)$. Then $S e_A=c z_A S_0 e_A$
with $c=(1+Z^{-1})/2$ for the first diagonal and
$c=\prod_j(1+z_j^{-1})/8$ for the second. Thus
$S^2=c^2 Z\,1=|c|^2\,1$. From $bS=-Sb^*$ it follows that
$Sb=-b^*S$ wherever $c\ne0$, and hence everywhere by continuity.
The exterior relations give $B^2=\sum_j|z_j-1|^2\,1$. For $t>0$,
\[
 (B\pm tS)^2=\left(\sum_j|z_j-1|^2+t^2|c|^2\right)1 .
\]
The scalar is positive since $c=1$ at the only zero of $B$.
Thus $U_t=(B+tS)(B-tS)^{-1}|_{\ev}$ is a unitary path for $t>0$.
At $\theta=t\xi$, uniformly on compact sets of $\xi$, the limits of
$B/t$ and $S$ are
\[
 B_0(\xi)=-\ip\sum_j \xi_j(\epsilon_j-\iota_j),\qquad
 S_0|_p=\ip^{p(p-1)+1}\star .
\]
They anticommute and $S_0^2=1$. Therefore $U_t(t\xi)$ tends to
$V(\xi)=\cay(M(\xi))$ with $M(\xi)=\ip B_0(\xi)S_0|_{\ev}$.
For $|\theta|\ge Rt$ in the centered fundamental cube,
$\|tSB^{-1}\|\le C/R$. Factoring out $B$ on the right gives
$\|U_t-1\|\le C'/R$ for large $R$.

\proofpart{The local model on the character torus}
Choose a ball about zero inside $(-\pi,\pi)^3$ and a smooth radial
orientation-preserving diffeomorphism $h$ from it onto $\R^3$,
equal to the identity on a smaller inner ball and satisfying
$|h(\theta)|\ge|\theta|$. Put $V(h(\theta)/t)$ on the ball and
the identity outside.
Because the model equals the identity outside the ball (in particular
near the boundary of the fundamental cube $[-\pi,\pi]^3$), it extends
continuously to a global unitary family on $\widehat T^3$, since $V$
tends to $1$ at infinity. The norm distance from $U_t$ to this
model tends to zero as $t\downarrow0$. First choose $R$ large
for the tails, using $\|V(\xi)-1\|\le 2/(1+|\xi|^2)^{1/2}$, then take
$t$ small enough that $Rt$ lies inside the inner ball where
$h(\theta)=\theta$ and the error is small on $|\theta|\le Rt$.
On the remaining annulus $|h(\theta)/t|\ge|\theta|/t\ge R$.
The straight segment stays invertible. Thus one may compute on the
one-point compactification
of $\R^3$ with a single finite matrix. For a smooth model one can choose $1/|h|$
flat at the ball boundary.

\proofpart{Multiplicity and sign}
In the basis $1,e_{23},e_{31},e_{12}$ one finds
\[
 M(\xi)(a,v)=(\ip\,\xi\cdot v,-\ip(a\xi+\xi\times v)),\qquad
 V(\xi)=\frac{(|\xi|^2-1)1+2\ip M(\xi)}{1+|\xi|^2}.
\]
Write $M_j=M(e_j)$. The Clifford relations hold and
$M_1M_2M_3=-\ip\,1_4$. Hence the complex Clifford representation
is the sum of two equivalent irreducible two-dimensional blocks.
In each block the displayed Cayley matrix is inverse stereographic
projection from $(\R^3)^+$ onto $SU(2)$ up to an orthogonal change
of coordinates, as is seen in a Pauli basis. The inclusion
$SU(2)\to U$ induces an isomorphism on $\pi_3$, so each block
represents a generator of $K_c^1(\R^3)$. The radial reparametrization
has degree one. The ball lies in a product of three short arcs.
Extension from the ball to this box sends a generator to a generator
by the degree-one collapse of their one-point compactifications.
The external product of the three interval generators therefore
identifies extension to the character torus with
$\pm\widehat u_1\widehat u_2\widehat u_3$. Both blocks have the same
sign. This proves the integral multiplicity using the combinatorial
family alone. We compute the sign for the displayed winding convention
separately.

For $A_j=V^{-1}\partial_j V$, at
$\xi=(r,0,0)$ one has
\[
 A_1=\frac{-2\ip M_1}{1+r^2},\qquad
 A_j=\frac{2\ip}{1+r^2}\,V^{-1}M_j\quad(j=2,3).
\]
Since $M_2 V^{-1}=V M_2$ and likewise for $M_3$, cyclicity gives
$3\operatorname{tr}(A_1[A_2,A_3])=192/(1+r^2)^3$.
Rotation covariance of the dot and cross products gives the same
density at radius $r$. Consequently the winding is
\[
 \nu_3=\frac{192\cdot4\pi}{24\pi^2}
        \int_0^\infty\frac{r^2\,dr}{(1+r^2)^3}=2.
\]
Replacing the quotient by its reciprocal gives $-2$.

\proofpart{An independent Fourier check}
Use a flat product metric on the core and the convention
$\partial_j\mapsto\ip\xi_j$. In the even-form basis
$e_0=1$, $e_k=\star dx_k$ the symbol matrices of \eqref{eq:analytic}
are $\gamma_j=-(dx_j\wedge-\iota_j)S_g$, with
\[
 \gamma_j e_0=\ip e_j,\qquad
 \gamma_j e_k=\ip\left(\sum_{\ell=1}^3\epsilon_{jk\ell}e_\ell
                     -\delta_{jk}e_0\right).
\]
They satisfy $\gamma_j\gamma_k+\gamma_k\gamma_j=2\delta_{jk}I_4$ and
$\gamma_1\gamma_2\gamma_3=\ip I_4$. The two irreducible summands thus
have the same volume sign. This accounts for the multiplicity two on
the analytic side. In our character coordinates
the zero Fourier mode has frequency $-\theta$, so the three
matrices above are $M_j=-\gamma_j$. The opposite volume signs reflect the change from the symbol
variable $\xi$ to the character variable $\theta$.

For completeness, to realize the pairing use parallel frames and
a smooth partition $\sum_l\chi_l^2=1$. Compression to the flat bundle
gives the flat twist since $\sum_l\chi_l\,d\chi_l=0$. The projection
preserves the domain and has bounded commutator. Passing to the block
diagonal therefore changes the operator by a bounded perturbation
and its bounded transform by a compact operator, by the resolvent
identity. This gives the product of \cref{lem:compression}.

On $[0,1)^3$ the right-action convention gives frequencies
$2\pi k-\theta$. In the Cayley family $\cay(\An_\theta/t)$ the
zero mode near the trivial character is exactly $V(\theta/t)$.
All other modes there, and all modes outside a small ball about
the trivial character, have frequencies uniformly bounded away
from zero. Their Cayley transforms differ from $1$ by $O(t)$.
Replacing the zero mode in its local frame by the compactified
model above and setting all other blocks equal to $1$ thus gives
a norm approximation as $t\downarrow0$. The finite block accounts
for the full winding.

\subsection{An odd index of winding number one}\label{sec:primitive}
To obtain a primitive higher index, put $Y_0=\Sigma(S^2\times S^2)$
and attach it to a manifold with fundamental group $\Z$. Take
\begin{equation}\label{eq:nonzero}
 X_1=(S^1\times\mathbb{CP}^2)\mathbin{\#}Y_0,
 \qquad \Ga=\Z ,
\end{equation}
with connected sum at regular points. On each link take the first
factor line in the hyperbolic middle form. By van Kampen the suspension contributes no fundamental group.
The classifying map $f_1:X_1\to B\Z=S^1$ is projection to the circle on the first summand, made constant near
the attaching ball by homotopy, and constant on the second.
The oriented trace of the connected sum is obtained by attaching a
single $1$-handle away from the ends, with constant map on the handle.
Its vertical faces are products. By \cref{cor:bord} the higher
index in $K_1(C_r^*\Z)$ equals that of $S^1\times\mathbb{CP}^2$,
since the suspension
summand has constant classifying map and zero odd index.

The winding in \eqref{eq:endwind} predicts the answer. To see the
orientation sign on both sides of the comparison, use a lifted circle
cell $e$ from $x$ to $xz$, with $be=x(z-1)$.
The cellular diagonal of $e$ is $x\otimes e+e\otimes xz$.
This formula follows by collapsing a maximal tree of a subdivided
circle and all its translates. Under $C_r^*\Z=C(S^1)$ write $z$ for
the coordinate unitary. Evaluation of the symmetrized tensor from
odd to even gives $(1+z)/2$. Over $\Q$ contract the chains of
$\mathbb{CP}^2$ to homology in degrees $0,2,4$ using the positive
line class. The diagonal of its fundamental class has three
anti-diagonal coefficients $1$. The product comparison uses the
Eilenberg--Zilber equivalence. The two product diagonals agree up to
homotopy by induction on products of simplices, which are contractible,
and the contraction of the second factor extends over $\Q\Z$. All
degrees surviving in that factor are even.

In degrees $1,3,5$ the phases of \eqref{eq:signature} are $-,+,-$.
With even output ordered by $0,2,4$, the relevant blocks are
\[
 B_{\ev,\mathrm{odd}}=(z-1)I_3,\quad
 S_{\ev,\mathrm{odd}}=\tfrac{1+z}{2}
 \begin{pmatrix}0&0&-1\\0&1&0\\-1&0&0\end{pmatrix}.
\]
The constant matrix has eigenvalues $1,1,-1$. Opposite factors cancel
in the determinant, leaving
\[
 \det U(z)=\frac{3z-1}{z-3},\qquad \wind(\det U)=1 .
\]
The zero is inside the unit circle and the pole is outside.

The circle computation in the proof of \cref{main:A} identifies
$\mu_{\Z}:K_1(S^1)\to K_1(C_r^*\Z)$ as an isomorphism. Hence
$(f_1)_*\Kc(X_1)$ is itself a generator, and $\Kc(X_1)$ generates a
direct summand since its index has winding one.

We can check the sign on forms. With the product metric the twist
has boundary condition $u(1)=z^{-1}u(0)$. In local gauges the
operators differ by bounded continuous zeroth-order terms and
have norm-continuous compact resolvents. Off the harmonic forms of
$\mathbb{CP}^2$ the product Laplacian has a uniform positive lower
bound, so scaling the operator by $1/t$ contracts this part of the
Cayley family to $1$ as $t\downarrow0$. On the harmonic forms, all
of even degree, the product star is $dx\wedge\star_{\mathbb{CP}^2}$.
The phases $-,+,-$ and the positive middle intersection form give
$-\ip\,d/dx$ times the constant matrix above in normalized bases.

For $z=e^{\ip\theta}$ the scalar frequencies $2\pi k-\theta$ give
one downward crossing. After scaling, only the crossing mode on a
short arc can stay away from $1$ in the Cayley family. As in
\cref{sec:torus}, close that block by short arcs near $1$.
Since $d\arg\cay(\lambda)/d\lambda=-2/(1+\lambda^2)$, the limiting
argument change is $2\pi$. The three harmonic modes contribute
$1+1-1=1$. With the generator fixed, reversing orientation thus
changes the index from $1$ to $-1$.

\subsection{An order-two class killed by assembly}\label{sec:torsion}
Keep the singular summand $Y_0$ and change the smooth summand.
Set
\[
 R=\mathbb{RP}^5,\qquad X_0=R\mathbin{\#}Y_0 .
\]
We use the standard smoothings on the cores. Again both links have
hyperbolic middle form. Now $\pi_1(X_0)=\Z/2$ by van Kampen, so the
odd index group of the fundamental group is zero. To find out what
reaches the classifying space, we compare the signature class with
one obtained from the double cover. The possible ambiguity in halving
a class downstairs disappears upstairs, where the group is free.

\begin{prop}[The double cover and the classifying map]\label[proposition]{prop:rp}
Let $P:\widetilde X_0\to X_0$ be the connected double cover and
$f_P:X_0\to B(\Z/2)$ its classifying map. Then
$K_1(X_0)\cong\Z^3\oplus\Z/4$ and $K_1(\widetilde X_0)\cong\Z^5$.
There is a unique $\xi\in K_1(\widetilde X_0)$ with $4\xi=\Kc(\widetilde X_0)$, and
\begin{equation}\label{eq:rp}
 \Kc(X_0)=\Ka(X_0)=2P_*\xi+\tau ,
\end{equation}
where $\tau$ is the unique element of order two in $K_1(X_0)$.
Moreover,
\begin{equation}\label{eq:rpimage}
 \ker (f_P)_*=\im P_*,\qquad
 \im (f_P)_*\cong\Z/8,\qquad
 (f_P)_*\Kc(X_0)=(f_P)_*\tau\ne0 .
\end{equation}
Thus the signature class has infinite order on $X_0$ and order two after push-forward by $f_P$. For every countable discrete group $\Ga$ and
every $f:X_0\to B\Ga$, the pairing $\mu_f$ vanishes on all of $K_1(X_0)$.
\end{prop}
\begin{proof}
\proofpart{The two suspension coordinates}
Write $c:X_0\to R$ for the collapse
of the punctured suspension, using a collar to identify the quotient
with $R$. For $i=1,2$, the suspended projection onto the $i$th factor maps
$Y_0$ to $S^3$. Follow it by collapse outside a small oriented closed
ball $B_i$ in the open cylinder of $S^3$, chosen so its preimage misses
the attaching ball. This degree-one postcomposition lets us extend by
a constant over the punctured $R$, defining $h_i:X_0\to S^3$.

We claim that
\[
 (c_*,h_{1*},h_{2*}):K_1(X_0)\longrightarrow
 K_1(R)\oplus K_1(S^3)^{\oplus2}
\]
is an isomorphism. Let $A$ be the punctured $Y_0$ in $X_0$. Choose the ball removed from
$Y_0$ inside its open top cell, using the product cell structure on
$S^2\times S^2$ with one zero-cell and one two-cell in each factor.
The punctured cell retracts onto its attaching sphere relative to that
sphere. Thus $A$ retracts onto the suspension of $S^2\vee S^2$,
which becomes $S^3\vee S^3$ upon collapsing the contractible
basepoint arc. The two suspended projections give the two coordinates
on $\widetilde K_1(A)$, since postcomposition by a degree-one map
does not change them. In particular $\widetilde K_0(A)=0$ and the
map $K_1(A)\to K_1(X_0)$ is split injective, with left inverse given
in these coordinates by the $h_i$. The pair sequence with $X_0/A=R$
now gives the asserted isomorphism onto the three factors.

In each application of \cref{lem:ext} we may match triangulations
and orders separately by \cref{prop:ind}. Using the punctured $R$ as common core gives
$c_*\Kc(X_0)=\Kc(R)=\Ka(R)$ by \cref{main:D}, since collapsing a closed ball in $R$
amounts, up to homotopy, to the identity under the collar identification.

For $h_i$ the relevant core is $B_i\times S^2$. It also occurs in the
oriented sphere $\dd(B_i\times D^3)$, with orientations chosen to agree.
On both spaces the map factors through collapse of the exterior of
this core, followed by projection to $B_i/\dd B_i$. On the sphere
this map extends over $B_i\times D^3$ by the same projection, so is
null-homotopic. Hence \cref{lem:ext} gives $h_{i*}\Kc(X_0)=0$.

\proofpart{The multiplicity on projective space}
Rosenberg and Weinberger computed the signature class of real
projective spaces in \cite[Lemma 13, Example 15 and Proposition 16]{RW}.
We give the five-dimensional symbol calculation to fix the even-form
convention and identify the Dirac class used for the covering map.

Let $L$ be the complex sign line on $R$ and put $t=[L]-1$.
The circle bundle $R=S(\mathcal O(-2))\to\mathbb{CP}^2$ is the quotient
of $S(\mathcal O(-1))=S^5$ by the fiberwise antipodal map, so the
pullback of $\mathcal O(-1)$ identifies with $L$ (its tautological unit
section on $S^5$ changes sign under the deck transformation). Since
$K^1(\mathbb{CP}^2)=0$,
the $K$-theory Thom sequence quotients the projective bundle ring
by $1-[\mathcal O(-2)]$ up to a unit. It gives
\[
 K^0(R)=\Z[t]/(t^3,2t+t^2)=\Z\oplus(\Z/4)t
 \quad\text{as an additive group}.
\]
Indeed the additive relations on $t,t^2$ are $2t+t^2=0$ and
$2t^2=0$. Eliminating $t^2$ leaves exactly $4t=0$, so $2t\ne0$.

We need the multiplicity bundle of the even-form operator, since its
rank alone would miss torsion. On $S^5\subset\R^6$ let tangent
Clifford multiplication by $v$ at $x$ be the restriction of the even
product $c_6(x)c_6(v)$ to a fixed
complex half-spin space of dimension four, with $c_6(v)^2=-|v|^2$.
The Clifford relations hold since $v$ is orthogonal to $x$, and the
product is unchanged under $(x,v)\mapsto(-x,-v)$. Choose the overall sign of tangent multiplication so that the
oriented Clifford volume acts by $\ip$. We obtain an irreducible
Clifford module $E$ on $R$ whose underlying complex vector bundle
is trivial of rank four. Its unitary Clifford frames define a
$\operatorname{Spin}^c$ structure. Write $\beta_R$ for the resulting
$\operatorname{Spin}^c$ Dirac class. Cap product with this class
identifies $K^0(R)$ with $K_1(R)$ by Poincar\'e duality
\cite[Theorem 3.1]{BOS}.

On forms write $\gamma(v)=v^\flat\wedge-\iota_v$ and
$C=\gamma(e_1)\cdots\gamma(e_5)$ in an oriented orthonormal frame. On
$k$-forms $C=(-1)^{k(k+1)/2}\star$, so $S_g=-C$ on even forms
by \eqref{eq:analytic}. Under the symbol identification
\[
 \Lambda^{\ev}T^*R\otimes\C\simeq \mathrm{Cl}^0_{\C}(TR)
 \simeq\operatorname{End}(E)=E\otimes E^*,
\]
the commutator of $\An_R$ with a function $a$ is left multiplication
by $-\ip\gamma(\nabla a)C$. Since $-\ip C$ acts as the identity on $E$, this is tangent Clifford multiplication
on the first factor. Thus the signature operator has the symbol of
the Dirac operator twisted by $E^*$. Write $c_I$ for the Clifford monomial associated
to an increasing multi-index of even length. For $I\ne J$, the product $c_I^*c_J$ is, up to sign, a nonempty
even monomial in orthonormal Clifford generators. Conjugation by any
generator in that monomial negates it. Hence
$\operatorname{tr}(c_I^*c_J)=4\delta_{IJ}$, including the diagonal
by unitarity. Multiplying the symbol identification by $1/2$ makes
it unitary. The operators then differ by a zeroth-order term, and
triviality of $E$ gives $\Ka(R)=4\beta_R$.

\proofpart{The contribution of the two sheets}
The antipodal map of $S^5$ has degree $+1$. Orient $S^5$ by pullback
along $p:S^5\to R$. The lifted Dirac
class $g$ generates $K_1(S^5)$ by the same duality.
Sections upstairs identify downstairs with sections twisted by the
permutation bundle of the two sheets, whose constant and alternating
lines are $\C$ and $L$. The lifted connection respects this splitting.
Consequently
\[
 p_*g=(2+t)\cap\beta_R,\qquad
 \Ka(R)-2p_*g=-2t\cap\beta_R .
\]
By duality and the order of $t$, the second class has order exactly two.

\proofpart{Returning to the singular space}
The double cover is obtained by
attaching a copy of $A$ at each of the two lifted balls in $S^5$.
Collapsing both copies gives $\tilde c:\widetilde X_0\to S^5$ with
$cP=p\tilde c$, using lifted collars. Repeating the first step with
the two copies of $A$ gives coordinates $K_1(S^5)\oplus\Z^4$.
Here we collapse one copy at a time, applying the pair sequence to a
single connected copy at each step. The two projections on the other
copy factor through the first collapse.

For the first coordinate take a single closed ball in the untouched
part of $S^5$ as common core. Its exterior collapse has degree one
on $S^5$ and factors through $\tilde c$ upstairs. Thus \cref{lem:ext}
gives $\tilde c_*\Kc(\widetilde X_0)=\Kc(S^5)=4g$, using
\cref{main:D} and the lifted symbol calculation. The other four
coordinates vanish by the same $B_i\times S^2$ argument as before.
In these coordinates $\Kc(\widetilde X_0)=(4g,0,0,0,0)$, so
$\xi=(g,0,0,0,0)$ is the unique solution. We record the entire
map $P_*$, since it will also compute the kernel in \eqref{eq:rpimage}.

Write $u=t\cap\beta_R$, so that $K_1(R)=\Z\beta_R\oplus(\Z/4)u$.
Let $h_{i,+}$ and $h_{i,-}$ agree with $h_iP$ on the indicated
copy of $A$ and take the basepoint everywhere else. These are exactly
the two lifted projection coordinates for index $i$. The map $h_iP$
factors through $S^3\vee S^3$ with these components, followed by the
fold. Together with $cP=p\tilde c$ this gives
\[
 P_*(ng,a_+,a_-)=\big(n(2\beta_R+u),a_++a_-\big),
 \qquad a_+,a_-\in\Z^2 .
\]
Thus $\Kc(X_0)=(4\beta_R,0)$ and $\tau=(-2u,0)$. This proves
\eqref{eq:rp} by \cref{main:E}. In particular
$P_*\Kc(\widetilde X_0)=2\Kc(X_0)$.

\proofpart{What reaches the classifying space}
Let $j:R\hookrightarrow\mathbb{RP}^{\infty}=B(\Z/2)$ be the
skeletal inclusion. The collapse $c$ induces an isomorphism on
fundamental groups, so $f_P\simeq jc$. By the formula for $P_*$,
the collapse induces an isomorphism from $\operatorname{coker} P_*$ onto
\[
 K_1(R)/p_*K_1(S^5)
   =\langle\beta_R,u\mid 4u=0,\ 2\beta_R+u=0\rangle
   \cong\Z/8 .
\]
In these coordinates the quotient sends $(m\beta_R+ru,a)$ to
$m-2r\pmod 8$. The sign line gives the first relation and the two sheets give the second.

The same quotient occurs in the next skeleton. The attaching map
of the six-cell of $\mathbb{RP}^6$ is precisely $p$. The reduced
cofiber sequence
\[
 S^5\xrightarrow{p}R\longrightarrow\mathbb{RP}^6
\]
therefore identifies $K_1(\mathbb{RP}^6)$ with this quotient,
since $\widetilde K_0(S^5)=0$. We must still check that its elements
survive all further attachments.

Attaching an odd cell gives an injection on $K_1$, since the
relative $K_0$ vanishes. Attaching a $2m$-cell kills the image of
$K_1(S^{2m-1})$ under the attaching double cover. The composite
\[
 S^{2m-1}\longrightarrow\mathbb{RP}^{2m-1}
       \longrightarrow\mathbb{RP}^{2m-1}/\mathbb{RP}^{2m-2}
       \cong S^{2m-1}
\]
has degree two up to sign. Indeed the middle space is orientable,
and collapse of the lower skeleton has degree one up to sign.
The composite thus acts by $\pm2$ on the odd $K$-homology of the
sphere. The subgroup killed is infinite cyclic and meets the old
torsion trivially. Induction and passage to the direct limit show
that $K_1(\mathbb{RP}^6)$ injects into $K_1(B(\Z/2))$.

Consequently $\ker(f_P)_*=\im P_*$, and the image is the cyclic
subgroup just computed. Both $4\beta_R$ and $-2u$ represent $4$
modulo $8$, proving \eqref{eq:rpimage}. In particular $\Kc(X_0)$
does not come from upstairs, although twice this class does.

\proofpart{What reaches the index group}
For arbitrary $f:X_0\to B\Ga$ the image $H=f_*\pi_1(X_0)$ is finite
and $f$ factors up to homotopy through $BH$. Extension of coefficients
along $C_r^*H\to\A$ carries the corresponding flat bundle to
$\mathcal V_f$. Thus $\mu_f$ factors through $K_1(C_r^*H)=0$,
since $C_r^*H$ is finite dimensional.
\end{proof}

The difference $\tau$ already occurs on the smooth summand $R$.
The two suspension coordinates show why it survives the connected
sum. Both $\Kc(X_0)$ and $2P_*\xi$ are intrinsic and independent of
the markings. They agree after inverting $2$ and under all Mishchenko
pairings. The integral comparison in \cref{main:E} identifies the
first as the analytic class, while $(f_P)_*$ distinguishes the two.

\medskip\noindent\emph{Where the information is lost.}
For each universal cover we can now follow the signature class
through the two maps at the start of this section.
\begin{center}
\small
\begin{tabular}{@{}llll@{}}
\toprule
Space & $\Kc$ on the space & Image in $K_1(B\Ga)$ & Higher index\\
\midrule
$\Sigma T^2$ & $\pm2$ times a generator & $0$ & $0$\\
$X_1$ & primitive & generator & winding $1$\\
$X_0$ & infinite order & $4$ in the image $\Z/8$ & $0$\\
\bottomrule
\end{tabular}
\end{center}
The two zero indices thus have different explanations. On
$\Sigma T^2$ the classifying map already kills the class. On $X_0$
it retains the parity of every multiple of the signature class,
and assembly erases this last distinction. On $X_1$ the winding
number recovers the multiple itself.

\subsection{Limits of the construction}
Three features of isolated points enter the proof. The cover is
trivial over each cone, every residual diagonal
term can be filled in a single shrinking star, and the collapsed
exceptional set has zero odd $K$-homology. Positive-dimensional
singular strata need not have any of these properties. In particular
a local system of middle homology introduces a transport problem not
tested by these examples. The arguments also give no uniform bound
for subdivision sequences with unbounded local complexity.

For example, suppose the closed exterior of an open core deformation retracts onto a
closed singular stratum $B$. With $Y$ the one-point compactification
of that core, the pair sequence contains
\[
 K_1(B)\longrightarrow K_1(X)\longrightarrow K_1(Y)
 \xrightarrow{\delta}K_0(B).
\]
The obstruction to extending a prescribed class still lies in
$K_0(B)$. When it vanishes, the possible differences of lifts form
the image of $K_1(B)$ in $K_1(X)$. Which of these differences, if any,
can actually be realized by varying the boundary data?

For isolated points this image vanishes. On the torus suspension
the Betti numbers already separate the two markings on the first
page. A finer question is whether a secondary invariant of the
controlled complexes can distinguish markings with isomorphic
graded homology and the same signature class, while remaining
invariant under subdivision.

\subsection*{Acknowledgements}
I am grateful to my doctoral advisor, Zhizhang Xie, for his guidance
and for the many stimulating directions he suggested over the years.
The questions studied in this paper grew out of my doctoral work on
higher signatures of non-Witt spaces.

\subsection*{Use of artificial intelligence}
I made extensive use of GPT Astra and Gemini Neon in the research
and writing of this paper. These AI systems assisted me in exploring
mathematical ideas, developing and refining proofs, constructing
examples, searching for counterexamples, and identifying gaps in
arguments. They also assisted in the preparation, organization, and
revision of the manuscript. I take full responsibility for the
mathematical claims, proofs, and exposition of this paper, including
any errors that may remain.

\end{document}